\documentclass[12pt,a4paper,reqno]{amsart}
\usepackage[T1]{fontenc}
\usepackage{lmodern,amssymb,amsmath,amsfonts,amsthm,mathtools,mathrsfs}
\usepackage[margin=1.08in]{geometry}
\usepackage{microtype,enumitem}
\usepackage{xcolor}
\microtypesetup{expansion=false}
\usepackage[hidelinks]{hyperref}
\usepackage{aliascnt}
\newtheorem{theorem}{Theorem}[section]
\newaliascnt{proposition}{theorem}
\newtheorem{proposition}[proposition]{Proposition}
\aliascntresetthe{proposition}
\newaliascnt{lemma}{theorem}
\newtheorem{lemma}[lemma]{Lemma}
\aliascntresetthe{lemma}
\newaliascnt{corollary}{theorem}
\newtheorem{corollary}[corollary]{Corollary}
\aliascntresetthe{corollary}
\theoremstyle{definition}
\newaliascnt{definition}{theorem}
\newtheorem{definition}[definition]{Definition}
\aliascntresetthe{definition}
\theoremstyle{remark}
\newaliascnt{remark}{theorem}
\newtheorem{remark}[remark]{Remark}
\aliascntresetthe{remark}
\usepackage[nameinlink,capitalise,noabbrev]{cleveref}
\crefname{theorem}{Theorem}{Theorems}
\crefname{proposition}{Proposition}{Propositions}
\crefname{lemma}{Lemma}{Lemmas}
\crefname{corollary}{Corollary}{Corollaries}
\crefname{definition}{Definition}{Definitions}
\crefname{remark}{Remark}{Remarks}
\newcommand{\T}{\mathbb T}
\newcommand{\R}{\mathbb R}
\newcommand{\N}{\mathbb N}
\newcommand{\Z}{\mathbb Z}
\newcommand{\M}{\mathcal M}
\newcommand{\E}{\mathcal E}
\newcommand{\Prob}{\mathcal P}

\newcommand{\Lip}{\operatorname{Lip}}
\newcommand{\id}{\operatorname{id}}
\newcommand{\Leb}{\operatorname{Leb}}
\newcommand{\D}{\mathcal D}
\newcommand{\Q}{\mathscr Q}
\newcommand{\EE}{\mathbb E}
\newcommand{\PP}{\mathbb P}
\newcommand{\TV}{\operatorname{TV}}
\newcommand{\KL}{D_{\mathrm{KL}}}
\newcommand{\hdim}{\dim_{\mathrm H}}
\newcommand{\ind}{\operatorname{ind}}
\let\le\leqslant\let\leq\leqslant\let\ge\geqslant
\setlist[itemize]{leftmargin=2em}
\setlist[enumerate]{leftmargin=2.4em}
\title[Common invariant measures and minimality]{Common invariant measures and minimality\\ for circle maps}

\author{Yao Tong}
\thanks{School of Mathematical Sciences, Peking University,
Beijing 100871, China.\\
\textit{Email address}: \href{mailto:2401110024@stu.pku.edu.cn}{\nolinkurl{2401110024@stu.pku.edu.cn}}}
\date{}
\hypersetup{pdftitle={Common invariant measures and minimality for circle maps},pdfauthor={Yao Tong},pdfsubject={Zero-dimensional exceptional rotations, common invariant measures, and semigroup minimality}}

\begin{document}
\begin{abstract}
We prove that, for $1\leq r\leq \infty$, a $C^r$-generic pair of
Lebesgue-preserving expanding circle maps acts minimally and has Lebesgue
measure as its unique common invariant probability. Among all expanding
pairs, absence of common invariant probabilities is open and dense, and
minimality is generic. 

More strongly, for every locally bi-Lipschitz
$f$ and $C^{1+\alpha}$ expanding $g$, the pair
$(R_t\circ f,g)$, where $R_t(x)=x+t$, acts minimally for all $t\in\T$
outside a set of Hausdorff dimension zero and has Lebesgue measure as
its unique common invariant probability if both maps preserve it, and
no common invariant probability otherwise. For translated
$\times2,\times3$ pairs, we classify the parameters at which uniqueness
fails. At each such parameter the space of common invariant probabilities
is affinely homeomorphic to that of the original pair.
\end{abstract}
\maketitle

\setcounter{tocdepth}{1}
\tableofcontents

\section{Introduction}
For an integer $a\ge2$, write $T_a(x)=ax\pmod1$ on $\T=\R/\Z$.
A single $T_a$ has many singular invariant probabilities and infinite
proper invariant compact sets. Furstenberg's landmark theorem
\cite{Furstenberg1967} revealed a sharp contrast: if $a,b\ge2$ are
multiplicatively independent, then every infinite closed set invariant
under both $T_a$ and $T_b$ is the whole circle. Thus two independent
multiplications rule out all infinite proper orbit closures; in
particular, every irrational point has a dense joint orbit. This is one
of the basic examples in which invariance under several expanding
dynamics produces rigidity that is unavailable for either generator alone.

Furstenberg's measure conjecture asks for the corresponding measure
classification: normalized Lebesgue measure should be the only atomless
common invariant probability. The closed-set theorem gives full support,
but does not exclude singular measures. After the early work of Lyons
\cite{Lyons1988}, Rudolph \cite{Rudolph1990} proved that, for coprime
$a,b$, a common invariant probability that is ergodic for the joint
action and has positive entropy for one generator must be Lebesgue
measure. Johnson \cite{Johnson1992} extended this positive-entropy
rigidity to nonlacunary multiplicative semigroups. For the classical
two-generator measure problem, these theorems leave the zero-entropy
case unresolved. They also became a basic model for higher-rank measure
rigidity. Their influence reaches well
beyond circle dynamics; for example, Einsiedler--Katok--Lindenstrauss
\cite{EinsiedlerKatokLindenstrauss2006} used positive-entropy measure
rigidity to show that the exceptional set in Littlewood's conjecture has
Hausdorff dimension zero. Related equidistribution results were obtained
by Feldman \cite{Feldman1993}, Host \cite{Host1995}, and
Johnson--Rudolph \cite{JohnsonRudolph1995}. For the related problem of
orbit density, Hochman \cite[Theorem~1.2]{Hochman2026DenseOrbits}
proved that, for multiplicatively independent $a,b$, the $T_b$-orbit of
$\mu$-almost every point is dense whenever $\mu$ is an atomless ergodic
$T_a$-invariant probability.

The classical $\times a,\times b$ theory therefore leads naturally to
the same two problems for general nonlinear expanding circle maps. On the measure
side, one asks whether two maps have a common invariant probability and,
when both preserve Lebesgue measure, whether it is the only one. On the
topological side, the problem is minimality: whether every semigroup
orbit is dense, or equivalently, whether the two maps have no nonempty
proper common forward invariant compact set.

Separate linearization does not reduce these questions to the classical
case: Shub's theorem \cite{Shub1969} topologically linearizes each
expanding circle map, but the conjugacies for two generators need not
agree. Commuting continuous circle maps always share an invariant
probability. For noncommuting pairs, existence can fail; even when
the Lebesgue measure is common, uniqueness and minimality remain separate
questions.

Earlier work treats some important nonlinear cases. Johnson--Rudolph
\cite{JohnsonRudolph1992} study simultaneous linearization in the
commuting case. For maps separately $C^2$-conjugate to multiplicatively
independent integer multiplications, Hochman
\cite[Corollary~1.5]{Hochman2012} proves that a common probability of
positive Hausdorff dimension, ergodic for both maps, is equivalent to
Lebesgue measure. In the same smooth-conjugacy setting,
Hochman--Shmerkin \cite[Corollary~1.11]{HochmanShmerkin2015} obtain
absolute continuity, assuming positive entropy on almost every ergodic
component for one generator. Hochman \cite{Hochman2018} also studies
smooth self-maps of multiplication-invariant sets.

\subsection{Main results}
We write $\Leb^1$ for normalized Lebesgue measure on $\T$.
For $1\leq r\leq \infty$, let
\begin{equation*}
 \begin{aligned}
 \E^r&=\{F\in C^r(\T,\T):\inf_\T|F'|>1\},\\
 \E^r(\Leb^1)&=\{F\in\E^r:F_*\Leb^1=\Leb^1\},
 \end{aligned}
\end{equation*}
with the $C^r$ topology and its relative topology, respectively. Let
$\Prob(\T)$ denote the Borel probability measures on $\T$. For continuous
$f,g$, put
\[
 \M(f,g)=\{\mu\in\Prob(\T):f_*\mu=g_*\mu=\mu\}.
\]
Let $\langle f,g\rangle$ denote all finite compositions of $f$ and $g$,
including the identity. Its action is \emph{minimal} if every semigroup
orbit is dense in $\T$, equivalently, if there is no nonempty proper
compact set $K$ with $f(K)\subset K$ and $g(K)\subset K$.

\begin{theorem}[Generic rigidity and minimality]\label{thm:generic-rigidity}
{For every $1\leq r\leq\infty$:}
\begin{enumerate}[label=\textup{(\roman*)},leftmargin=2.5em]
\item The pairs $(f,g)\in\E^r(\Leb^1)\times\E^r(\Leb^1)$ for which
$\M(f,g)=\{\Leb^1\}$ and $\langle f,g\rangle$ acts minimally form a
dense $G_\delta$ set in $\E^r(\Leb^1)\times\E^r(\Leb^1)$.
\item The pairs $(f,g)\in\E^r\times\E^r$ with $\M(f,g)=\varnothing$ form an open
dense set, while the pairs generating a minimal semigroup action form a
dense $G_\delta$ set.
\end{enumerate}
\end{theorem}

A stronger conclusion holds along every family obtained by
postcomposing one generator with a rotation and leaving the other fixed.
Write $R_t(x)=x+t$. A circle map is \emph{locally bi-Lipschitz} if its
restriction to a neighborhood of every point is bi-Lipschitz.

\begin{theorem}[Rotation rigidity and minimality]\label{thm:rotation-rigidity}
Let $\alpha>0$, let $f:\T\to\T$ be locally bi-Lipschitz, and let
$g\in\E^{1+\alpha}$. Then there exists a nonempty set
$E(f,g)\subset\T$ of Hausdorff dimension zero such that the following
hold for every $t\notin E(f,g)$.
\begin{enumerate}[label=\textup{(\roman*)},leftmargin=2.5em]
\item The semigroup $\langle R_t\circ f,g\rangle$ acts minimally.
\item We have
\[
 \M(R_t\circ f,g)=
 \begin{cases}
 \{\Leb^1\},& f_*\Leb^1=g_*\Leb^1=\Leb^1,\\
 \varnothing,&\text{otherwise}.
 \end{cases}
\]
\end{enumerate}
\end{theorem}

\begin{remark}\label{rem:rotation-parameters}
The parameters $t\in\T$ for which \textup{(i)} holds form a dense
$G_\delta$ set. Those for which \textup{(ii)} holds form a dense
$G_\delta$ set if both $f$ and $g$ preserve $\Leb^1$, and an open
dense set otherwise.
\end{remark}

Only the fixed generator $g$ is required to expand.
If we allow $\inf g'=1$, both conclusions of
\cref{thm:rotation-rigidity} can fail throughout a nondegenerate
interval of parameters, even for $f=T_2$
(Appendix~\ref{app:nonexpanding-obstruction}).
Appendix~\ref{app:uncountable-exceptions} gives smooth expanding
pairs arbitrarily close to $(T_2,T_2)$ for which both conclusions
fail simultaneously on a Cantor set of parameters.
In \cref{sec:generic} we deduce \cref{thm:generic-rigidity} from
\cref{thm:rotation-rigidity} by small rotations, using smooth
approximation only when $r=1$.

\subsection{Translations of the \texorpdfstring{$\times2,\times3$}{times 2, times 3} pair}
\label{subsec:affine-pairs}
Put $F_t=R_t\circ T_2$. For irrational $t$, the
identity
\[
 T_3\circ F_t=R_{2t}\circ F_t\circ T_3
\]
forces Lebesgue measure to be the unique common invariant probability.
For such $t$, Dayan--Ganguly--Weiss \cite[Theorem~1]{DayanGangulyWeiss2024}
prove that for every $0<p<1$, $\Leb^1$ is the unique stationary
probability, i.e., the unique $\mu\in\Prob(\T)$ satisfying
$p(F_t)_*\mu+(1-p)(T_3)_*\mu=\mu$.

For rational $t$, let $n(t)$ be the least positive integer $n$ such that
$2nt=0$ in $\T$. Set $n(t)=\infty$ for irrational $t$ and put
\[
 \mathscr E_{\mathrm{aff}}=
 \{t\in\T:n(t)<\infty\text{ and }\gcd(n(t),6)=1\}.
\]
\begin{proposition}[Translated $\times2,\times3$ pairs]
\label{prop:affine-rotation-classification}
The set $\mathscr E_{\mathrm{aff}}$ is countable and dense in $\T$.
\begin{enumerate}[label=\textup{(\roman*)},leftmargin=2.5em]
\item For every $t\notin\mathscr E_{\mathrm{aff}}$,
\[
 \M(F_t,T_3)=\{\Leb^1\}.
\]
\item For every $t\in\mathscr E_{\mathrm{aff}}$, the map
\[
 q_t(x)=n(t)x+n(t)t\pmod1
\]
induces an affine homeomorphism
\begin{equation*}
 \Phi_t=(q_t)_*:
 \M(F_t,T_3)\longrightarrow\M(T_2,T_3).
\end{equation*}
It fixes $\Leb^1$, preserves atomlessness in both directions, and satisfies
\begin{equation}\label{eq:affine-entropy-preservation}
 \begin{aligned}
 h_{\Phi_t\mu}(T_2)&=h_\mu(F_t),\\
 h_{\Phi_t\mu}(T_3)&=h_\mu(T_3),
 \end{aligned}
 \qquad\forall\,\mu\in\M(F_t,T_3).
\end{equation}
\end{enumerate}
\end{proposition}

For $t\in\mathscr E_{\mathrm{aff}}$, the measure $\Phi_t^{-1}(\delta_0)$
is an atomic common invariant probability. For each such $t$, uniqueness
of $\Leb^1$ among atomless common invariant probabilities is equivalent
to Furstenberg's $\times2,\times3$ conjecture.

The exceptional set for minimality is strictly larger.
\begin{equation}\label{eq:affine-nonminimality}
 \{t\in\T:\langle F_t,T_3\rangle\text{ is not minimal}\}
 =\mathbb Q/\mathbb Z.
\end{equation}
For irrational $t$, minimality follows from the uniqueness of the
stationary measure proved by Dayan--Ganguly--Weiss
\cite[Theorem~1]{DayanGangulyWeiss2024}. For rational $t$, the two
maps send a finite grid into itself. We give the short proof in
\cref{app:affine-rotation-family}.
In this example the two sets in \cref{rem:rotation-parameters} have
empty interior, since $\mathscr E_{\mathrm{aff}}$ and
$\mathbb Q/\mathbb Z$ are both dense.

At $t=1/6$ we have
$\M(R_{1/6}\circ T_2,T_3)=\{\Leb^1\}$, yet the six-point set
$\{j/6:0\le j<6\}$ is forward invariant under both maps, so the action is not minimal.

\subsection{Related perspectives}
For pairs of orientation-preserving $C^r$ circle diffeomorphisms,
$r\in\{1,2,\ldots,\infty\}$,
Kleptsyn--Kudryashov--Okunev
\cite[Theorem~1.5 and Remark~2.6]{KleptsynKudryashovOkunev2018}
establish a $C^r$-generic alternative between a proper strictly absorbing
finite union of open arcs and robust minimality, and record open dense
nonexistence of common invariant probabilities. Malicet
\cite[Theorem~A]{Malicet2017} proves local contraction for random circle
homeomorphisms without a common invariant probability.

For related results on rigidity, absolute continuity, and regularity
of stationary measures of random diffeomorphisms, see
Brown--Rodriguez Hertz
\cite{BrownRodriguezHertz2017}, Brown--Lee--Obata--Ruan
\cite{BrownLeeObataRuan2025}, and Gorodetski--Kleptsyn--Monakov
\cite{GorodetskiKleptsynMonakov2026}. For non-invertible circle maps,
Goverse--Kleptsyn \cite{GoverseKleptsyn2026} construct smooth examples
with an atomic physical stationary probability but no common invariant
probability.

Exceptional-parameter estimates are a central theme in fractal geometry.
Peres--Schlag \cite{PeresSchlag2000}, Hochman \cite{Hochman2014},
Shmerkin \cite{Shmerkin2014}, and Shmerkin--Solomyak
\cite{ShmerkinSolomyak2016} obtain dimension bounds, in several settings
zero-dimensional bounds, for exceptional parameters in projection,
convolution, and self-similar problems; see also
B\'ar\'any--Simon--\'Spiewak \cite{BaranySimonSpiewak2024} for
projection theorems holding simultaneously over families of measures.
For an example of uncountably many parameters yielding singular
convolutions, see Nazarov--Peres--Shmerkin
\cite{NazarovPeresShmerkin2012}.

Lamprinakis \cite{Lamprinakis2023} studies joint invariance for
expanding Markov maps, obtaining generic disjointness for compact
invariant sets of Hausdorff dimension below $1/2$.

Our entropy argument fits into the multiscale framework of
Furstenberg \cite{Furstenberg2008} and Hochman--Shmerkin
\cite{HochmanShmerkin2012}.
Related entropy-growth results for convolutions and full-entropy
joinings were obtained by Lindenstrauss--Meiri--Peres
\cite{LindenstraussMeiriPeres1999}. Furstenberg's intersection conjecture
\cite{Furstenberg1970} for multiplication-invariant sets
was resolved independently by Shmerkin \cite{Shmerkin2019},
using $L^q$ convolution estimates, and Wu \cite{Wu2019},
using ergodic-theoretic methods.
Wu \cite[Theorem~4.7]{Wu2025} proves growth estimates for
parameter-dependent sumsets, where the set added to each parameter
may vary with that parameter. Related arguments enter the
nonlinear dimension estimates of Li--Pan--Tong--Xu
\cite{LiPanTongXu2026}.

\subsection{Proof strategy}
The proofs in \cref{sec:zero-proof,sec:compact-proof} use the same
entropy growth estimate. Suppose for a contradiction that one of the
conclusions of \cref{thm:rotation-rigidity} fails on a set of positive
Hausdorff dimension. After restriction, we obtain a $\kappa$-Frostman
probability $\vartheta$ on this set, with $\kappa>0$, and a measurable
family of $G$-invariant probabilities $\mu_t$, where $G=g^2$. Put
\[
 \bar\mu=\int\mu_t\,d\vartheta(t),\qquad
 \sigma=\int(R_t\circ f)_*\mu_t\,d\vartheta(t).
\]
Write $H_n$ for entropy at dyadic level $n$. The Frostman bound
gives $H_n(\vartheta)\ge\kappa n-O(1)$. We aim to show that for
some $\varepsilon>0$ and all large $n$,
\[
 H_n(\sigma)\ge H_n(f_*\bar\mu)+\varepsilon n
 \ge H_n(\bar\mu)+\varepsilon n-C_f.
\]
Since $f$ is locally bi-Lipschitz, the second inequality holds
with $C_f$ depending only on $f$ (\cref{lem:quantization}).

If $f(x)$ and $t$ were independent under $d\mu_t(x)\,d\vartheta(t)$,
then $\sigma$ would be the convolution $(f_*\bar\mu)*\vartheta$.
We use the affinity of metric entropy on $G$-invariant measures
to show that dependence costs only $o(n)$ in the convolution
estimates (\cref{lem:mi,lem:conditional-addition}). Thus the linear
entropy growth given by Hochman's inverse theorem
\cite[Theorem~4.11]{Hochman2014} persists whenever $f_*\bar\mu$
has a local entropy gap on sufficiently many scales, as quantified
by the dyadic non-saturation condition in \cref{def:non-saturation}.

For common invariant measures, $\sigma=\bar\mu$ rules out such growth.
Both generators preserve pointwise dimension. If it falls below one
on a set of positive measure, we can restrict to an invariant part
where expansion gives the required non-saturation
(\cref{lem:dynamical-non-saturation}). This leaves only the absolutely
continuous case, which we settle by a Fourier argument.

For minimality, we work with common invariant sets missing a fixed
open arc. Their compact union has box dimension less than one,
giving uniform non-saturation (\cref{lem:uniform-support}).
Moreover, its dimension equals that of its largest member
(\cref{lem:compact-family-dimension}). By passing to sets of nearly
equal dimension, we can choose the $\mu_t$ so that $\bar\mu$ has
almost as much entropy as their union allows. Forward invariance
keeps $\sigma$ there as well, ruling out uniform entropy growth.
\subsection*{Acknowledgments and further work}
The author thanks Aaron Brown, whose lectures on stationary measures
at the July 2026 summer school in Beijing inspired this problem.
The proof draws on Hochman's works on entropy growth 
and on the author's joint work with Li, Pan, and Xu
\cite{LiPanTongXu2026}.

This paper was mostly complete by September 2026.
The author thanks Disheng Xu and Jialun Li for subsequent discussions. These discussions have convinced the author that
the same mechanism should yield an analogous uniqueness theorem for
stationary measures. The author is preparing a separate paper on this
more delicate problem.

\subsection*{Use of AI}
The author developed the proof strategy independently.
Under the author's guidance, GPT-5.6 are used to assisted with several technical
details, calculations, and the construction of the
counterexamples in the appendices. It also helped locate  some additional
background references. As an additional check, the author used GPT-6.3
to obtain Lean proofs of the main results (available on
\href{https://github.com/yao-tong-523/Lean-for-Common-invariant-measures-and-minimality-for-circle-maps}{GitHub}).
The author fully understands this paper and takes full
responsibility for its contents.

\section{Basic facts for circle maps}\label{sec:basic}

\subsection{Conventions and lifts of circle maps}
The logarithm $\log$ and all entropies are to base two, with
$0\log 0=0$. We use $\ln$ and $\exp$ for the natural logarithm and
exponential.
For metric entropy and ergodic decompositions, see \cite{Walters1982}.

We work with standard Borel spaces, that is, measurable spaces
isomorphic to Borel subsets of complete separable metric spaces.
For a metric space $Y$, the space $\Prob(Y)$ of Borel probabilities
on $Y$ carries the weak topology. For a Borel set $A$, $\mu|_A$ denotes
the unnormalized restriction $B\mapsto\mu(A\cap B)$. An acip is an
absolutely continuous invariant probability.

We use open balls and the circle metric
$d_\T(x,y)=\min_{j\in\Z}|\widetilde x-\widetilde y-j|$, where
$\widetilde x,\widetilde y$ are lifts of $x,y$. A probability $\mu$
is \emph{exact dimensional} if its local dimension exists and is
constant $\mu$-almost everywhere. We denote this constant by $\dim\mu$.
A probability $\vartheta$ on $\T$ is \emph{$\kappa$-Frostman} if
$\vartheta(J)\le C_\vartheta|J|^\kappa$ for some $C_\vartheta<\infty$
and every arc $J$.
For $\mu\in\Prob(\T)$, we write
\[
 \widehat\mu(k)=\int_\T e^{-2\pi ikx}\,d\mu(x),\qquad k\in\Z.
\]

In the proofs we may take $0<\alpha<1$ by decreasing the regularity
exponent if necessary. Every $C^1$ local diffeomorphism of $\T$ is
locally bi-Lipschitz. A circle map $f$ is locally bi-Lipschitz if and
only if it admits a lift $\widetilde f:\R\to\R$ and constants
$0<m_f\le L_f<\infty$ such that
\begin{equation}\label{eq:bilipschitz-lift}
 m_f|x-y|\le|\widetilde f(x)-\widetilde f(y)|\le L_f|x-y|
 \qquad(x,y\in\R).
\end{equation}
Indeed, compactness gives uniform local bounds. The lift is locally
injective and hence strictly monotone, so the bounds add over
sufficiently fine subdivisions of any interval. The converse follows
by restricting to short intervals.
The identity $\widetilde f(x+1)=\widetilde f(x)+\deg f$ then gives
$\deg f\ne0$. Over any arc $J$ of length less than one, $f$ has
$|\deg f|$ inverse branches, each with image of length at most $|J|/m_f$.

\subsection{The acip}

\begin{proposition}[The acip and entropy]
\label{prop:acip}
Let $F\in\E^{1+\alpha}$. It has a unique acip $\mu_F$, equivalent to
$\Leb^1$. For every $F$-invariant probability $\eta$,
\begin{equation}\label{eq:entropy-equality}
 h_\eta(F)\le\int\log_2|F'|\,d\eta,
 \qquad
 h_\eta(F)=\int\log_2|F'|\,d\eta
       \quad\Longleftrightarrow\quad\eta=\mu_F.
\end{equation}
Moreover, $\mu_{F^N}=\mu_F$ for every $N\ge1$, and
$F_*\Leb^1=\Leb^1$ if and only if $\mu_F=\Leb^1$.
\end{proposition}
\begin{proof}
The existence of an ergodic $\mu_F\sim\Leb^1$ and
\eqref{eq:entropy-equality} follow from Walters
\cite[Theorem~15; Section~3.1]{Walters1978},
with local Jacobian $|F'|$.
Ergodicity gives uniqueness among acips. Since $\mu_F$ is also an
acip for every $F^N$, uniqueness for $F^N$ gives $\mu_{F^N}=\mu_F$.
The assertion about $\Leb^1$ is immediate.
\end{proof}

\subsection{Cylinders and pointwise dimensions}
\label{subsec:full-branches}

Every $G\in\E^1$ has $|\deg G|\ge2$ and a fixed point.
In arguments using cylinders, we take a fixed point of the expanding
map as the spatial origin and use this coordinate for all spatial
dyadic partitions and lifts. 

Let $G\in\E^1$ preserve orientation, and choose its lift with
$\widetilde G(0)=0$. Set
\[
 Q_j(y)=\widetilde G^{-1}(y+j),\qquad
 I_j=Q_j([0,1)),\qquad 0\le j<\deg G.
\]
For a word $w=w_0\cdots w_{n-1}$, put
\[
 Q_w=Q_{w_0}\circ\cdots\circ Q_{w_{n-1}},
 \qquad I_w=Q_w([0,1)).
\]
For the empty word $\varnothing$, set
$Q_\varnothing=\id$ and $I_\varnothing=[0,1)$.
The partition $\Q=\{I_j\}$ has dynamical refinements
\[
 \Q^n=\bigvee_{j=0}^{n-1}G^{-j}\Q
     =\{I_w:|w|=n\}.
\]
Write $w_n(x)$ for the unique word of length $n$ with $x\in I_{w_n(x)}$.
The half-open convention assigns every boundary point to a unique
atom, and uniform expansion makes $\Q$ generating.

For the rest of this subsection, assume $G\in\E^{1+\alpha}$.
\begin{lemma}[Cylinder geometry]\label{lem:cylinder-geometry}
Set $\lambda=\inf G'>1$. There are constants $C_G\ge1$ and $c_1>0$,
depending only on $G$, such that for every word $w$ and every symbol $j$,
\[
 \begin{gathered}
 |I_w|\le\lambda^{-|w|},\\
 C_G^{-1}|I_w|\le Q_w'(u)\le C_G|I_w|\quad(0\le u\le1),\\
 c_1|I_w|\le |I_{wj}|\le |I_w|.
 \end{gathered}
\]
\end{lemma}
\begin{proof}
The chain rule gives $Q_w'\le\lambda^{-|w|}$. Moreover,
\[
 |\ln Q_w'(u)-\ln Q_w'(v)|
 \le[\ln G']_{C^\alpha}\sum_{k=1}^{|w|}\lambda^{-\alpha k}
 \le\frac{[\ln G']_{C^\alpha}}{\lambda^\alpha-1}.
\]
Since $\int_0^1Q_w'=|I_w|$, the derivative bounds follow with
$C_G=\exp([\ln G']_{C^\alpha}/(\lambda^\alpha-1))$.
Finally, $I_{wj}=Q_w(I_j)\subset I_w$ gives the last bounds with
$c_1=C_G^{-1}\min_j|I_j|$.
\end{proof}

\begin{lemma}[Pointwise dimension and ergodic components]
\label{lem:nonergodic-dimension}
For every $G$-invariant probability $\mu$, the local dimension exists
for $\mu$-almost every $x$ and satisfies
\[
 \delta_\mu(x):=\lim_{r\downarrow0}
       \frac{\log\mu(B(x,r))}{\log r}
 =\frac{h_{\Xi(x)}(G)}{\displaystyle\int\log_2G'\,d\Xi(x)},
\]
where $\Xi(x)$ is the $G$-ergodic component at $x$. The ratio belongs to
$[0,1]$. If $\delta_\mu=1$ almost everywhere, then $\mu=\mu_G$.
\end{lemma}
\begin{proof}
For arbitrary invariant measures, Barreira--Wolf
\cite[Theorem~5]{BarreiraWolf2006} give the pointwise-dimension formula
for conformal expanding maps.
By \cref{prop:acip}, the ratio lies in $[0,1]$ and equals $1$
only when $\Xi(x)=\mu_G$. Hence $\delta_\mu=1$ almost everywhere
implies
\[
 \mu=\int\Xi(x)\,d\mu(x)=\mu_G.      \qedhere
\]
\end{proof}
We fix a common Borel version for use with measurable families.
\begin{lemma}[A common version of the dimension function]
\label{lem:universal-dimension}
Let $G\in\E^{1+\alpha}$ preserve orientation. There is a Borel function
$d:\T\to[0,1]$ with $d\circ G=d$ such that, for every $G$-invariant
probability $\mu$,
\begin{equation}\label{eq:universal-dimension-function}
 d(x)=\delta_\mu(x)=\dim\Xi(x)
 \quad\text{for $\mu$-almost every $x$},
\end{equation}
where $\Xi(x)$ is the $G$-ergodic component at almost every point for
every such $\mu$.
\end{lemma}
\begin{proof}
On the Borel set where the empirical probabilities
$N^{-1}\sum_{j=0}^{N-1}\delta_{G^jx}$ converge to an ergodic probability,
let $\Xi(x)$ be that limit; set $\Xi(x)=\mu_G$ elsewhere.
The ergodic theorem and ergodic decomposition identify this limit with
the ergodic component for almost every point of every invariant
probability. Removing the first term of an empirical average does not
change its limit, so $\Xi\circ G=\Xi$ everywhere.
Since $\Q$ is a finite generator, the function
$\eta\mapsto h_\eta(G)=\lim_k k^{-1}H_\eta(\Q^k)$ is Borel on invariant
probabilities. Hence
\[
 d(x)=\frac{h_{\Xi(x)}(G)}{\int\log_2G'\,d\Xi(x)}
\]
is Borel, belongs to $[0,1]$, and satisfies $d\circ G=d$.
The claimed almost-everywhere identities follow from
\cref{lem:nonergodic-dimension}.
\end{proof}

\begin{lemma}[Invariant dimension levels]\label{lem:dimension-levels}
If a Lipschitz map $F:\T\to\T$ also preserves the probability $\mu$ in
\cref{lem:nonergodic-dimension}, then
\[
 \delta_\mu(Fx)=\delta_\mu(x)
 \quad\text{for }\mu\text{-almost every }x.
\]
\end{lemma}
\begin{proof}
For $L=\max\{1,\Lip F\}$, invariance gives
\[
 \mu(B(Fx,Lr))
 =\mu(F^{-1}B(Fx,Lr))
 \ge\mu(B(x,r)).
\]
Hence $\delta_\mu\circ F\le\delta_\mu$ almost everywhere. Since
\[
 \int(\delta_\mu-\delta_\mu\circ F)\,d\mu=0,
\]
the nonnegative difference vanishes almost everywhere.
\end{proof}
\section{Entropy growth under dependent translations}
\label{sec:entropy-mixtures}
Ruzsa and Tao developed entropy analogues of sumset inequalities
\cite{Ruzsa2009,Tao2010}. Our direct input is Hochman's inverse theorem
(\cref{thm:hochman}), from which we derive
\eqref{eq:averaged-convolution}. The conditional block comparison
\eqref{eq:dependent-block-comparison} then controls dependence and proves
\cref{thm:robust-growth}, which is the main theorem in this section.

\subsection{Entropy of partitions and observables}
The entropy identities below are standard; see
\cite[Chapter~2]{CoverThomas2006}. Work on a probability space
$(\Omega,\mathcal F,\PP)$, and write $\EE_\PP$ for integration.
For finite measurable partitions $\mathscr A,\mathscr B$, set
\[
 \begin{aligned}
 H_\PP(\mathscr A)&=-\sum_{A\in\mathscr A}\PP(A)\log_2\PP(A),\\
 H_\PP(\mathscr A\mid\mathscr B)
   &=H_\PP(\mathscr A\vee\mathscr B)-H_\PP(\mathscr B).
 \end{aligned}
\]
For a finite probability vector $p$, write $H(p)=-\sum_a p(a)\log_2p(a)$.
An observable is a measurable map to a standard Borel space. Its law
is the pushforward of $\PP$ under this map. For a finite-valued
observable $A$ and an arbitrary observable $T$, we write
\[
 H_\PP(A):=H_\PP(\sigma(A))=H(A_*\PP),
\]
\[
 H_\PP(A\mid T):=H_\PP(\sigma(A)\mid \sigma(T))
 =\EE_\PP H\bigl((\PP(A=a\mid T))_a\bigr),
\]
where conditional entropy with respect to a sub-$\sigma$-algebra has
its usual meaning. Commas group
observables, as in $H_\PP(A,B\mid T)=H_\PP((A,B)\mid T)$.
For finite-valued $A,B$, the chain rules are
\[
 \begin{aligned}
 H_\PP(A,B)&=H_\PP(B)+H_\PP(A\mid B),\\
 H_\PP(A,B\mid T)&=H_\PP(B\mid T)+H_\PP(A\mid B,T).
 \end{aligned}
\]
Define mutual information by
\[
 I_\PP(T;A)=I_\PP(A;T)=H_\PP(A)-H_\PP(A\mid T).
\]
The chain rules and the monotonicity under conditioning give
\begin{equation}\label{eq:information-increment}
 \begin{aligned}
 0&\le I_\PP(T;A,B)-I_\PP(T;B)\\
  &=H_\PP(A\mid B)-H_\PP(A\mid B,T)
   \le H_\PP(A\mid B).
 \end{aligned}
\end{equation}
Mutual information is nonincreasing under measurable maps of either
observable: $\sigma(\phi(T))\subset\sigma(T)$ gives
$I_\PP(\phi(T);A)\le I_\PP(T;A)$, and taking $B=\psi(A)$ in
\eqref{eq:information-increment} gives
$I_\PP(T;\psi(A))\le I_\PP(T;A)$.

For probability vectors $p,q$ on the same finite set, define relative
entropy and total variation distance by
\[
 \KL(p\Vert q)=\sum_a p(a)\log_2\frac{p(a)}{q(a)},\qquad
 \TV(p,q)=\frac12\sum_a|p(a)-q(a)|.
\]
Terms with $p(a)=0$ vanish; if $p(a)>0=q(a)$, then
$\KL(p\Vert q)=+\infty$. For finite-valued $A,B$,
\[
 I_\PP(A;B)=\KL\bigl((A,B)_*\PP\,\Vert\,A_*\PP\otimes B_*\PP\bigr),
\]
where $\otimes$ denotes the product probability. Thus mutual information
vanishes precisely when the joint law is the product law, that is,
when $A$ and $B$ are independent. Write
\[
 b_2(u)=-u\log_2u-(1-u)\log_2(1-u),\qquad 0\le u\le1,
\]
for binary entropy.
\begin{lemma}[Finite-distribution estimates]\label{lem:finite-information}
Let $p,q$ be probabilities on a common finite set. For every map
$\Phi$ from that set to a set of at most $M$ points,
\begin{equation}\label{eq:finite-information-bounds}
 \begin{aligned}
 \TV(p,q)^2
 &\le\frac{\ln2}{2}\KL(p\Vert q),\\
 |H(\Phi_*p)-H(\Phi_*q)|
 &\le b_2(\TV(p,q))+\TV(p,q)\log_2M.
 \end{aligned}
\end{equation}
In particular, we can take $\Phi=\id$.
Moreover, for $0\le b\le1$,
\begin{equation}\label{eq:finite-mixture-entropy}
 (1-b)H(p)+bH(q)
 \le H((1-b)p+bq)
 \le b_2(b)+(1-b)H(p)+bH(q).
\end{equation}
\end{lemma}

\begin{proof}
For \eqref{eq:finite-mixture-entropy}, introduce a binary variable
selecting $p$ or $q$ and apply the entropy chain rule.
The first bound in \eqref{eq:finite-information-bounds} is Pinsker's
inequality \cite[Lemma~11.6.1]{CoverThomas2006}, with the
base-two entropy and total-variation conventions used here.

It remains to prove the second one. Suppose
$0<\TV(p,q)<1$ and set
\[
 c(a)=\min\{p(a),q(a)\}.
\]
Since
\[
 \sum_a c(a)=1-\TV(p,q),
\]
the vectors
\[
 r_0=\frac{c}{1-\TV(p,q)},\qquad
 p_1=\frac{p-c}{\TV(p,q)},\qquad
 q_1=\frac{q-c}{\TV(p,q)}
\]
are probabilities, and
\[
 \begin{aligned}
 p&=(1-\TV(p,q))r_0+\TV(p,q)p_1,\\
 q&=(1-\TV(p,q))r_0+\TV(p,q)q_1.
 \end{aligned}
\]
Pushforward by $\Phi$ preserves these decompositions. Applying
\eqref{eq:finite-mixture-entropy} gives
\[
 \begin{aligned}
 H(\Phi_*p)-H(\Phi_*q)
 &\le b_2(\TV(p,q))+\TV(p,q)
       \bigl(H(\Phi_*p_1)-H(\Phi_*q_1)\bigr)\\
 &\le b_2(\TV(p,q))+\TV(p,q)\log_2M.
 \end{aligned}
\]
Interchanging $p$ and $q$ gives the reverse bound. If $\TV(p,q)=0$,
the pushforwards agree; if $\TV(p,q)=1$, both entropies belong to
$[0,\log_2M]$.
\end{proof}

\subsection{Dyadic restrictions and partition entropy}
For probabilities $\nu,\eta$ on $\R$, their convolution $\nu*\eta$
is the pushforward of $\nu\otimes\eta$ under $(x,y)\mapsto x+y$.
For finitely supported probabilities $p$ and $q$, if we write $p(x)=p(\{x\})$, this is
\[
 (p*q)(z)=\sum_xp(x)q(z-x).
\]
Convolution always uses real or integer addition, not addition modulo one.

For real addition and rescaling, we represent circle points and
probabilities on $[0,1)$.
For $n\ge0$ and $0\le a<2^n$, write
\[
 \begin{gathered}
 D_{n,a}=[a2^{-n},(a+1)2^{-n})\pmod1,\qquad
 \D_n=\{D_{n,a}:0\le a<2^n\},\\
 \ind_n(x)=a\quad\Longleftrightarrow\quad x\in D_{n,a}.
 \end{gathered}
\]
We reserve $\D_n(x)$ for the \emph{atom} of $\D_n$ containing $x$.
For a circle probability $\rho$, abbreviate
\[
 H_n(\rho):=H_\rho(\D_n),\qquad
 h_n(\rho):=\frac{H_n(\rho)}n\quad(n\ge1).
\]
For a circle-valued observable $U$ on $(\Omega,\mathcal F,\PP)$, the
finite-valued observable $U_n=\ind_n\circ U$ records the atom index.
The pushforward identity is
\begin{equation}\label{def:entropy}
 H_{\PP}(U_n)=H_{\PP}(U^{-1}\D_n)
             =H_{U_*\PP}(\D_n)=H_n(U_*\PP).
\end{equation}

Metric entropy is denoted separately by
$h_\mu(F)$.
On $\R$, $\D_n$ denotes the full grid of half-open intervals
$[a2^{-n},(a+1)2^{-n})$, $a\in\Z$, and the same notation $H_n,h_n$
uses this grid. For $\nu\in\Prob([0,1))$, define
its probability vector associated with $\D_n$ by
\[
 \nu[n](a)=\nu([a2^{-n},(a+1)2^{-n})),\qquad 0\le a<2^n.
\]
Thus $H(\nu[n])=H_n(\nu)$, and $\nu[n]*\eta[n]$ is a probability
vector on the integers $0,\ldots,2^{n+1}-2$.

If $Q=D_{i,a}$ has positive $\rho$-mass, its \emph{dyadic component} is
\[
 \rho^Q=(x\mapsto2^ix-a)_*
                  \left(\frac{\rho|_Q}{\rho(Q)}\right),
 \qquad \rho^{x,i}:=\rho^{\D_i(x)}.
\]
The component $\rho^{x,i}$ is a probability on $[0,1)$ and depends
only on $\D_i(x)$.
Atoms of zero mass may be assigned any probability. The partition chain
rule gives the identity
\begin{equation}\label{eq:component-chain-rule}
 \int H_m(\rho^{x,i})\,d\rho(x)
 =H_\rho(\D_{i+m}\mid\D_i)=H_{i+m}(\rho)-H_i(\rho).
\end{equation}

\begin{lemma}[Partition entropy under locally bi-Lipschitz maps]\label{lem:quantization}
For a locally bi-Lipschitz circle map $f$, there is $C_f<\infty$ such
that for every circle probability $\mu$ and $n\ge1$,
\begin{equation}\label{eq:entropyf}
 |H_n(f_*\mu)-H_n(\mu)|\le C_f.
\end{equation}
The same constant works with $\D_n$ replaced by any partition of $\T$
into finitely many half-open arcs of equal length.
\end{lemma}
\begin{proof}
Let $\mathscr A$ be a partition into $N\ge2$ equal half-open arcs.
An interval of length $\ell$ meets at most $\lceil N\ell\rceil+2$ cells
of the corresponding periodic grid on $\R$; projection to $\T$ cannot
increase this count. The image of a lifted source arc under
$\widetilde f$ has length at most $L_f/N$, so a source arc meets at most
$\lceil L_f\rceil+2$ atoms of $f^{-1}\mathscr A$. Conversely, the inverse
image of a target arc consists of $|\deg f|$ arcs of length at most
$(m_fN)^{-1}$, meeting at most
$|\deg f|(\lceil m_f^{-1}\rceil+2)$ source arcs in total. Consequently,
\[
 \begin{aligned}
 H_\mu(f^{-1}\mathscr A\mid\mathscr A)
     &\le\log_2(\lceil L_f\rceil+2),\\
 H_\mu(\mathscr A\mid f^{-1}\mathscr A)
     &\le\log_2\bigl(|\deg f|(\lceil m_f^{-1}\rceil+2)\bigr),\\
 H_{f_*\mu}(\mathscr A)-H_\mu(\mathscr A)
     &=H_\mu(f^{-1}\mathscr A\mid\mathscr A)
                    -H_\mu(\mathscr A\mid f^{-1}\mathscr A).
 \end{aligned}
\]
Take $C_f$ to be the larger of the first two bounds. The case $N=1$
is immediate, and $N=2^n$ gives \eqref{eq:entropyf}.
\end{proof}

\subsection{Non-saturation criterion and entropy growth}
For $0\le D<1$, integers $m,n\ge1$, and a circle probability $\rho$,
write
\[
 \mathcal B_{m,n}^D(\rho)
 :=\frac1n\sum_{i=0}^{n-1}
       \rho\{x:h_m(\rho^{x,i})>D\}.
\]
This is the average mass, over scales $0,\ldots,n-1$, of dyadic
components whose normalized entropy with respect to $\D_m$ exceeds
$D$. It is determined by the masses of the atoms of $\D_{n+m-1}$.

\begin{definition}[Dyadic non-saturation]\label{def:non-saturation}
Let $0\le D<1$ and $0\le q<1$. A probability $\rho\in\Prob(\T)$
is \emph{$(D,q)$-dyadically non-saturated} if, for some integer $m\ge2$,
\begin{equation}\label{eq:non-saturation}
 \limsup_{n\to\infty}\mathcal B_{m,n}^D(\rho)\le q.
\end{equation}
\end{definition}
The condition is averaged over scales, at one fixed depth $m$ that may
depend on $\rho,D,q$. The averages need not converge, and no uniform
rate is assumed.

\begin{theorem}[Entropy growth with dependent translation]
\label{thm:robust-growth}
Let $0\le D<1$, let $m\ge2$ be an integer, and let
$0\le q<\kappa\le1$. Define $Y,T,Z:\T^2\to\T$ by
\[
 Y(y,t)=y,\qquad T(y,t)=t,\qquad Z(y,t)=y+t\pmod1.
\]
There exist $\varepsilon>0$ and an integer $n_0\ge1$, depending only
on $D,m,q,\kappa$, such that for every integer $n\ge n_0$ and every
$\Gamma\in\Prob(\T^2)$, the conditions
\[
 \mathcal B_{m,n}^D(Y_*\Gamma)\le q,\qquad
 H_\Gamma(T_n)\ge\kappa n,\qquad
 I_\Gamma(Y_n;T_n)\le\varepsilon n
\]
imply
\[
 H_\Gamma(Z_n)\ge H_\Gamma(Y_n)+\varepsilon n,
\]
where the entropy is defined in \eqref{def:entropy}.
\end{theorem}
\begin{remark}
By the first two bounds, $H_\Gamma(T_n)/n$ exceeds the average mass
of spatial components with normalized entropy above $D$ by at least
$\kappa-q>0$. On sufficiently long blocks, this gap gives a positive average
entropy gain for the product laws of the dyadic components
(\cref{lem:averaged-convolution}). The mutual information bound
controls the loss in passing back to the joint law
(\cref{lem:conditional-addition}). For the invariant families in
\cref{sec:non-saturation}, this mutual information is sublinear in $n$
by \cref{lem:mi}.
\end{remark}

\subsection{Independent addition and the inverse theorem}
For $\nu,\eta\in\Prob([0,1))$ and $k\ge1$, put
\[
 F_k(\nu,\eta)=H(\nu[k]*\eta[k])-H_k(\nu).
\]
This is the entropy increase from adding the level-$k$ dyadic
indices under the product probability.

\begin{lemma}[Block-entropy identities]
For $\rho\in\Prob([0,1))$ and $n\ge k\ge1$,
\begin{equation}\label{eq:block-telescope}
 0\le kH_n(\rho)-\sum_{i=0}^{n-k}
       \bigl(H_{i+k}(\rho)-H_i(\rho)\bigr)\le k(k-1).
\end{equation}
For $\nu,\eta\in\Prob([0,1))$,
\begin{equation}\label{eq:discrete-growth-bounds}
 0\le F_k(\nu,\eta)\le H_k(\eta)\le k,
 \qquad H_k(\nu*\eta)\le H_k(\nu)+F_k(\nu,\eta)+1.
\end{equation}
\end{lemma}
\begin{proof}
Since $H_0(\rho)=0$ and
$0\le H_{j+1}(\rho)-H_j(\rho)\le1$, telescoping gives
\[
 kH_n(\rho)-\sum_{i=0}^{n-k}
 \bigl(H_{i+k}(\rho)-H_i(\rho)\bigr)
 =
 \sum_{r=0}^{k-1}
 \bigl(H_n(\rho)-H_{n-r}(\rho)+H_r(\rho)\bigr).
\]
For each $0\le r\le k-1$, both $H_n(\rho)-H_{n-r}(\rho)$
and $H_r(\rho)$ belong to $[0,r]$. Summing proves
\eqref{eq:block-telescope}.

For \eqref{eq:discrete-growth-bounds}, work under
$\PP=\nu\otimes\eta$, let $U,V$ be the coordinate maps, and put
$A=\lfloor2^kU\rfloor$, $B=\lfloor2^kV\rfloor$. Independence gives
\[
 H_\PP(A)=H_\PP(A+B\mid B)
 \le H_\PP(A+B)\le H_\PP(A)+H_\PP(B),
\]
hence $0\le F_k(\nu,\eta)\le H_k(\eta)\le k$.
Moreover, $C=\lfloor2^k(U+V)\rfloor-A-B\in\{0,1\}$, so
\[
 H_k(\nu*\eta)=H_\PP(A+B+C)
 \le H_\PP(A+B)+1=H_k(\nu)+F_k(\nu,\eta)+1. \qedhere
\]
\end{proof}

We use the equal-parameter entropy form of Hochman's inverse theorem
\cite[Theorem~4.11; Definitions~2.6 and~3.9]{Hochman2014}.
\begin{theorem}[Hochman's inverse theorem]\label{thm:hochman}
For every $0<\epsilon<1$ and integer $m\ge2$, there are $\delta>0$
and $n_*\in\N$ such that the following holds for $n\ge n_*$.
If $\nu,\eta\in\Prob([0,1))$ satisfy
\[
 H_n(\nu*\eta)<H_n(\nu)+\delta n,
\]
there are disjoint sets $U,V\subset\{0,\ldots,n\}$ with
$|U\cup V|\ge(1-\epsilon)n$ such that
\[
 \begin{aligned}
 \nu\{x:h_m(\nu^{x,i})>1-\epsilon\}&>1-\epsilon
       &&(i\in U),\\
 \eta\{y:h_m(\eta^{y,i})<\epsilon\}&>1-\epsilon
       &&(i\in V).
 \end{aligned}
\]
\end{theorem}

The next consequence compares parameter entropy directly with the
average mass of high-entropy spatial components.
\begin{lemma}[An averaged convolution bound]\label{lem:averaged-convolution}
Given $0\le D<1$, $m\ge2$ and $0<a<1$, there are $0<c\le1$ and
$k_0\ge1$ such that, for every $k\ge k_0$ and
$\nu,\eta\in\Prob([0,1))$,
\begin{equation}\label{eq:averaged-convolution}
 \frac{F_k(\nu,\eta)}k
 \ge c\bigl(h_k(\eta)-\mathcal B_{m,k}^D(\nu)-a\bigr).
\end{equation}
\end{lemma}
\begin{proof}
Choose
\[
 0<\epsilon<\min\{1-D,\,1/2,\,a/10\},
\]
and take $\delta,n_*$ from \cref{thm:hochman}, with $\delta\le1$.
Set $c=\delta/2$ and choose
$k_0\ge\max\{n_*,2m/a,2/\delta\}$ so that $m/k_0\le a/2$.

If $F_k\ge ck$, it follows because the expression in parentheses is
at most $h_k(\eta)\le1$.
If $F_k(\nu,\eta)<ck$, then \eqref{eq:discrete-growth-bounds} gives
\[
 H_k(\nu*\eta)\le H_k(\nu)+F_k(\nu,\eta)+1
                  <H_k(\nu)+\delta k.
\]
Take the sets from \cref{thm:hochman} and discard the index $k$.
Denote the remaining sets by $U,V\subset\{0,\ldots,k-1\}$; then
$|U\cup V|\ge(1-\epsilon)k-1$. Since $1-\epsilon>D$,
\[
 (1-\epsilon)|U|\le k\mathcal B_{m,k}^D(\nu).
\]
For $r\in V$, the integral of $h_m(\eta^{y,r})$ is at most
$\epsilon+\epsilon=2\epsilon$: the integrand is below $\epsilon$
outside a set of $\eta$-mass less than $\epsilon$, and is always at most one.
Using \eqref{eq:component-chain-rule} and \eqref{eq:block-telescope},
\begin{align*}
 h_k(\eta)
 &\le\frac1k\sum_{r=0}^{k-1}\int h_m(\eta^{y,r})\,d\eta(y)
             +\frac{m-1}{k}\\
 &\le\frac{k-|V|}{k}+2\epsilon+\frac{m-1}{k}\\
 &\le\frac{|U|}{k}+3\epsilon+\frac{m}{k}\\
 &\le\frac{\mathcal B_{m,k}^D(\nu)}{1-\epsilon}
             +3\epsilon+\frac{m}{k}\\
 &\le\mathcal B_{m,k}^D(\nu)+5\epsilon+\frac{m}{k}
 \le\mathcal B_{m,k}^D(\nu)+a.
\end{align*}
The penultimate inequality uses $\mathcal B_{m,k}^D(\nu)\le1$ and
$\epsilon/(1-\epsilon)\le2\epsilon$. Thus the right-hand side of
\eqref{eq:averaged-convolution} is nonpositive, and $F_k\ge0$ proves it.
\end{proof}

\subsection{Conditional distributions and entropy comparison}
We compare dependent addition with the independent entropy increments
$F_k$. At each scale $i$, only the conditional joint distribution within
a pair of level-$i$ dyadic atoms is replaced by a product distribution;
the $\Gamma$-mass of each pair is retained.

For $\Gamma\in\Prob(\T^2)$, use $Y,T,Z$ from
\cref{thm:robust-growth}. For $i\ge0$ and $k\ge1$, define
\begin{equation}\label{eq:refinement-indices}
 A_{i,k}=Y_{i+k}-2^kY_i,\qquad
 B_{i,k}=T_{i+k}-2^kT_i.
\end{equation}
Within the respective atoms of $\D_i$, these indices label the
$2^k$ subatoms of $\D_{i+k}$, taking values in
$\{0,\ldots,2^k-1\}$. The marginal components
\begin{equation}\label{eq:marginal-components}
 \nu_i(y,t)=(Y_*\Gamma)^{y,i},\qquad
 \eta_i(y,t)=(T_*\Gamma)^{t,i}
\end{equation}
depend only on $Y_i$ and $T_i$, respectively, and satisfy
\begin{equation}\label{eq:marginal-refinement-laws}
 \nu_i[k](a)=\Gamma(A_{i,k}=a\mid Y_i),\qquad
 \eta_i[k](b)=\Gamma(B_{i,k}=b\mid T_i).
\end{equation}
In contrast, the conditional joint probability vector
\begin{equation}\label{eq:joint-refinement-law}
 \gamma_{i,k}
 =\bigl(\Gamma(A_{i,k}=a,B_{i,k}=b\mid Y_i,T_i)\bigr)_{0\le a,b<2^k}
\end{equation}
conditions on both level-$i$ indices. These conditional vectors are
constant on each pair of level-$i$ atoms and are defined arbitrarily
on null atoms. All expectations below use the joint law $\Gamma$,
not products of marginal weights. The next lemma identifies the
average relative entropy with a mutual-information increment and
bounds the resulting entropy loss under addition.

\begin{lemma}[Conditional information and addition]
\label{lem:conditional-addition}
For every $\Gamma\in\Prob(\T^2)$, $i\ge0$ and $k\ge1$,
\begin{equation}\label{eq:KLidentity}
 \EE_\Gamma\KL(\gamma_{i,k}\Vert\nu_i[k]\otimes\eta_i[k])
 =I_\Gamma(Y_{i+k};T_{i+k})-I_\Gamma(Y_i;T_i).
\end{equation}
Moreover, for every $n\ge k\ge1$,
\begin{equation}\label{eq:dependent-block-comparison}
 \begin{split}
 \frac{H_\Gamma(Z_n)-H_\Gamma(Y_n)}n
 &\ge\frac1{nk}\sum_{i=0}^{n-k}\EE_\Gamma F_k(\nu_i,\eta_i)
       -\frac{k-1}{n}-\frac3k-\frac{k+1}{k}
       \sqrt{\frac{k\ln2}{2n}\,I_\Gamma(Y_n;T_n)}.
 \end{split}
\end{equation}
\end{lemma}

\begin{proof}
Fix $i\ge0$ and $k\ge1$. Expanding relative entropy with
\eqref{eq:marginal-refinement-laws}--\eqref{eq:joint-refinement-law}
and then using \eqref{eq:refinement-indices} and the chain rule gives
\begin{align*}
 &\EE_\Gamma\KL(\gamma_{i,k}\Vert\nu_i[k]\otimes\eta_i[k])\\
 &\quad=H_\Gamma(A_{i,k}\mid Y_i)+H_\Gamma(B_{i,k}\mid T_i)
       -H_\Gamma(A_{i,k},B_{i,k}\mid Y_i,T_i)\\
 &\quad=I_\Gamma(Y_{i+k};T_{i+k})-I_\Gamma(Y_i;T_i).
\end{align*}
This proves \eqref{eq:KLidentity}.

We next compare the sums of the refinement indices. In each pair of
level-$i$ atoms of positive joint mass, apply \cref{lem:finite-information} to $(a,b)\mapsto a+b$, whose
range has fewer than $2^{k+1}$ points. Averaging and using $b_2\le1$
gives
\begin{equation}\label{eq:refinement-sum-entropy}
 \begin{aligned}
 H_\Gamma(A_{i,k}+B_{i,k}\mid Y_i,T_i)
 &\ge\EE_\Gamma H(\nu_i[k]*\eta_i[k])-1\\
 &\quad-(k+1)\EE_\Gamma
       \TV(\gamma_{i,k},\nu_i[k]\otimes\eta_i[k]).
 \end{aligned}
\end{equation}
Cauchy--Schwarz, Pinsker's inequality \eqref{eq:finite-information-bounds},
and \eqref{eq:KLidentity} yield
\begin{equation}\label{eq:refinement-variation}
 \begin{aligned}
 \EE_\Gamma\TV(\gamma_{i,k},\nu_i[k]\otimes\eta_i[k])
 &\le\left(\frac{\ln2}{2}\,
 \EE_\Gamma\KL(\gamma_{i,k}\Vert\nu_i[k]\otimes\eta_i[k])\right)^{1/2}\\
 &=\sqrt{\frac{\ln2}{2}
       \bigl(I_\Gamma(Y_{i+k};T_{i+k})-I_\Gamma(Y_i;T_i)\bigr)}.
 \end{aligned}
\end{equation}

To pass to circle addition, set
\[
 c_r=\lfloor\{2^rY\}+\{2^rT\}\rfloor\in\{0,1\},
 \qquad \{x\}=x-\lfloor x\rfloor.
\]
The variable $c_r$ is the correction between the sum of the two
level-$r$ dyadic indices and the level-$r$ index of the real sum. Indeed,
\[
 Y_r+T_r+c_r
 =\lfloor2^r(Y+T)\rfloor
 =Z_r+2^r\lfloor Y+T\rfloor.
\]
The identities at $r=i$ and $r=i+k$ give
\[
 \begin{aligned}
 Z_i&=(Y_i+T_i+c_i)\bmod2^i,\\
 A_{i,k}+B_{i,k}
 &=Z_{i+k}-2^kZ_i+2^kc_i-c_{i+k}.
 \end{aligned}
\]
These hold also for $i=0$. Thus $(Y_i,T_i,c_i,c_{i+k})$ determines
$Z_i$ and the difference $A_{i,k}+B_{i,k}-Z_{i+k}$. Hence
\begin{equation}\label{eq:circle-refinement-entropy}
 \begin{aligned}
 H_\Gamma(A_{i,k}+B_{i,k}\mid Y_i,T_i)
 &\le H_\Gamma(A_{i,k}+B_{i,k},c_i,c_{i+k}\mid Y_i,T_i)\\
 &=H_\Gamma(c_i,c_{i+k}\mid Y_i,T_i)+H_\Gamma(Z_{i+k}\mid Y_i,T_i,c_i,c_{i+k})\\
 &\le2+H_\Gamma(Z_{i+k}\mid Z_i).
 \end{aligned}
\end{equation}
Combining \eqref{eq:refinement-sum-entropy},
\eqref{eq:refinement-variation}, and \eqref{eq:circle-refinement-entropy},
and subtracting
$\EE_\Gamma H_k(\nu_i)=H_\Gamma(Y_{i+k}\mid Y_i)$ gives
\begin{equation}\label{eq:single-block-addition}
 \begin{aligned}
 &H_\Gamma(Z_{i+k}\mid Z_i)-H_\Gamma(Y_{i+k}\mid Y_i)\\
 &\quad\ge\EE_\Gamma F_k(\nu_i,\eta_i)-3
       -(k+1)\sqrt{\frac{\ln2}{2}
       \bigl(I_\Gamma(Y_{i+k};T_{i+k})-I_\Gamma(Y_i;T_i)\bigr)}.
 \end{aligned}
\end{equation}

Finally, let $n\ge k$. Monotonicity of mutual information under
measurable maps gives $0\le I_\Gamma(Y_i;T_i)\le I_\Gamma(Y_{i+1};T_{i+1})$,
so
\begin{align*}
 \sum_{i=0}^{n-k}
 \bigl(I_\Gamma(Y_{i+k};T_{i+k})-I_\Gamma(Y_i;T_i)\bigr)
 &=\sum_{r=n-k+1}^{n}I_\Gamma(Y_r;T_r)
       -\sum_{r=0}^{k-1}I_\Gamma(Y_r;T_r)\\
 &\le k\,I_\Gamma(Y_n;T_n).
\end{align*}
By Cauchy--Schwarz,
\begin{align*}
 \sum_{i=0}^{n-k}
   \sqrt{I_\Gamma(Y_{i+k};T_{i+k})-I_\Gamma(Y_i;T_i)}&\le\left((n-k+1)\sum_{i=0}^{n-k}
       \bigl(I_\Gamma(Y_{i+k};T_{i+k})-I_\Gamma(Y_i;T_i)\bigr)
       \right)^{1/2}\\
 &\le\sqrt{nk\,I_\Gamma(Y_n;T_n)}.
\end{align*}
Apply \eqref{eq:block-telescope} to $Z_*\Gamma$ and $Y_*\Gamma$.
Then sum \eqref{eq:single-block-addition} and use $n-k+1\le n$ to obtain
\begin{align*}
 k\bigl(H_\Gamma(Z_n)-H_\Gamma(Y_n)\bigr)
 &\ge\sum_{i=0}^{n-k}
 \bigl(H_\Gamma(Z_{i+k}\mid Z_i)
       -H_\Gamma(Y_{i+k}\mid Y_i)\bigr)-k(k-1)\\
 &\ge\sum_{i=0}^{n-k}\EE_\Gamma F_k(\nu_i,\eta_i)
       -3n-k(k-1)\\
 &\quad-(k+1)\sqrt{\frac{nk\ln2}{2}\,I_\Gamma(Y_n;T_n)}.
\end{align*}
Dividing by $nk$ proves \eqref{eq:dependent-block-comparison}.
\end{proof}

\begin{proof}[Proof of \cref{thm:robust-growth}]
Put $a=(\kappa-q)/2$ and take $c,k_0$ from
\cref{lem:averaged-convolution}. Choose $k\ge k_0$ with $3/k\le ca/4$,
and then choose $0<\varepsilon\le ca/4$ and $n_0\ge k$ such that
\[
 2\sqrt{(\ln2)k\varepsilon/2}\le ca/4,
 \qquad \frac{(1+c)(k-1)}{n_0}\le ca/4.
\]
These choices depend only on $D,m,q,\kappa$.

Let $n\ge n_0$ and $\Gamma$ satisfy the hypotheses. Put
$\rho=Y_*\Gamma$ and use $\nu_i,\eta_i$ from
\eqref{eq:marginal-components}. The component chain rule
\eqref{eq:component-chain-rule} and \eqref{eq:block-telescope} give
\begin{equation}\label{eq:parameter-block-budget}
 \frac1n\sum_{i=0}^{n-k}\EE_\Gamma h_k(\eta_i)
 \ge\frac{H_\Gamma(T_n)}n-\frac{k-1}{n}
 \ge\kappa-\frac{k-1}{n}.
\end{equation}
For the spatial components, successive restriction and rescaling give
\begin{align*}
 \EE_\Gamma\mathcal B_{m,k}^D(\nu_i)
 &=\frac1k\sum_{r=0}^{k-1}\int\!\int
    \mathbf1_{\{h_m((\rho^{y,i})^{u,r})>D\}}
             \,d\rho^{y,i}(u)\,d\rho(y)\\
 &=\frac1k\sum_{r=0}^{k-1}
      \rho\{x:h_m(\rho^{x,i+r})>D\}.
\end{align*}
Here only $Y_*\Gamma=\rho$ is used. In the sum over
$0\le i\le n-k$, every index $i+r$ lies in $\{0,\ldots,n-1\}$
and occurs at most $k$ times. Thus the first hypothesis gives
\[
 \frac1n\sum_{i=0}^{n-k}\EE_\Gamma\mathcal B_{m,k}^D(\nu_i)
 \le\mathcal B_{m,n}^D(\rho)\le q.
\]
Averaging \eqref{eq:averaged-convolution} and using
\eqref{eq:parameter-block-budget} together with $\kappa-q-a=a$ yields
\begin{equation}\label{eq:positive-block-gain}
 \frac1{nk}\sum_{i=0}^{n-k}\EE_\Gamma F_k(\nu_i,\eta_i)
 \ge c\left(a-\frac{k-1}{n}\right).
\end{equation}
Apply \eqref{eq:dependent-block-comparison} and
\eqref{eq:positive-block-gain}. Since
$I_\Gamma(Y_n;T_n)\le\varepsilon n$ and $(k+1)/k\le2$,
\begin{align*}
 \frac{H_\Gamma(Z_n)-H_\Gamma(Y_n)}n
 &\ge ca-\frac{(1+c)(k-1)}n-\frac3k
       -2\sqrt{(\ln2)k\varepsilon/2}\\
 &\ge ca/4\ge\varepsilon.
\end{align*}
This proves the theorem.
\end{proof}

\section{Invariant families and dynamical non-saturation}
\label{sec:non-saturation}
The fixed expanding dynamics supplies two inputs for the parameter
argument: sublinear mutual information and non-saturation.

\subsection{Information in invariant barycenters}
The entropy formula for invariant mixtures gives sublinear mutual
information with the full parameter observable $T$. The finite-scale
bound needed later follows because $T_n$ is a measurable function of $T$.
\begin{lemma}[Sublinear parameter information]\label{lem:mi}
Let $G\in\E^1$, let $\vartheta$ be a probability on a standard Borel
space $S$, and let $t\mapsto\mu_t$ be a Borel family of probabilities
that are $G$-invariant for $\vartheta$-almost every $t$. Define the
probability $\Gamma$ on $S\times\T$ and its coordinate maps by
\[
 \Gamma(A\times B)=\int_A\mu_t(B)\,d\vartheta(t),\qquad
 T(t,x)=t,\quad X(t,x)=x.
\]
For every H\"older continuous circle map $f$, put $Y=f\circ X$. Then
\[
 I_\Gamma(T;X_n)=o(n),\qquad I_\Gamma(T;Y_n)=o(n).
\]
\end{lemma}

\begin{proof}
Redefine the family on a $\vartheta$-null set to make every $\mu_t$
$G$-invariant. Passing to $G^2$ if necessary, assume that $G$ preserves
orientation. Let $\Q$ be the full-branch generating partition from
\cref{subsec:full-branches}.
Let $W_k$ record the $\Q^k$-atom of $X$,
and put $\bar\mu=\int\mu_t\,d\vartheta(t)$.
The standard entropy formula for invariant mixtures, applied to this
common generator (see \cite[Proposition~9.6(2)]{ChaikaWeiss2024}), gives
\[
 h_{\bar\mu}(G)=\int h_{\mu_t}(G)\,d\vartheta(t).
\]
Since $H_\eta(\Q^k)\ge k h_\eta(G)$ for every invariant $\eta$,
\[
 \begin{aligned}
 0\le I_\Gamma(T;W_k)
 &=H_{\bar\mu}(\Q^k)-\int H_{\mu_t}(\Q^k)\,d\vartheta(t)\\
 &\le H_{\bar\mu}(\Q^k)-k h_{\bar\mu}(G)=o(k).
 \end{aligned}
\]
Choose $L\ge1$ and $0<\beta\le1$ with
$d_\T(fx,fy)\le Ld_\T(x,y)^\beta$, and write $\lambda=\inf G'>1$.
Take integers $k(n)=O(n)$ such that
$L\lambda^{-\beta k(n)}<2^{-n}$.
Every $\Q^{k(n)}$-atom has length at most $\lambda^{-k(n)}$.
Its connected image under $f$ has circle diameter less than $2^{-n}$,
so it is contained in an arc of length less than $2^{-n}$ and meets at
most two atoms of $\D_n$. Hence
$H_\Gamma(Y_n\mid W_{k(n)})\le1$, and
\eqref{eq:information-increment} yields
\[
 I_\Gamma(T;Y_n)
 \le I_\Gamma(T;W_{k(n)})+H_\Gamma(Y_n\mid W_{k(n)})
 \le o(k(n))+1=o(n).
\]
Taking $f=\id$ proves the assertion for $X_n$.
\end{proof}

\subsection{Dynamical non-saturation}
A bound on pointwise dimension does not directly supply the local
non-saturation required here. We pull back a covering of a set of large
measure at geometric stopping times and control the discarded mass by
invariance.
\begin{lemma}[Coverings at geometric stopping times]
\label{lem:stopped-cover}
Let $G\in\E^{1+\alpha}$ preserve orientation, let $f$ be locally
bi-Lipschitz, and put $\lambda=\inf G'>1$.
For $i\ge0$, let $\mathscr S_i$ be the partition into the first
cylinders of length at most $2^{-i}$, and let $n_i(x)$ be the depth of
the cylinder containing $x$. Thus, with $c_1$ as in \cref{lem:cylinder-geometry},
\begin{equation}\label{eq:stopping-geometry}
 c_12^{-i}\le |I_w|\le2^{-i}\quad(I_w\in\mathscr S_i),\qquad
 n_i(x)\le1+\frac{i}{\log_2\lambda}.
\end{equation}
For $A\subset\T$ and $m\ge1$, write
\[
 N_m(A)=\#\{Q\in\D_m:Q\cap A\ne\varnothing\},\qquad
 A_i=\{x:G^{n_i(x)}x\in A\}.
\]
Then there exists $B_*\ge1$, depending only on $G,f$, such that for all $i\ge0$,
$m\ge1$, $A\subset\T$, and $R\in\D_i$,
\begin{equation}\label{eq:stopped-cover-count}
 \#\{P\in\D_{i+m}:P\subset R,\ P\cap f(A_i)\ne\varnothing\}
 \le B_*N_m(A).
\end{equation}
\end{lemma}
\begin{proof}
Uniform expansion makes the stopping partition finite. The minimality
of the stopping depth and \cref{lem:cylinder-geometry} give
\eqref{eq:stopping-geometry}. 

For $i\ge1$ and $R\in\D_i$, the set $f^{-1}(R)$ consists of $|\deg f|$
arcs of length at most $m_f^{-1}2^{-i}$. Since every stopped cylinder has
length at least $c_12^{-i}$, each of these arcs meets at most
$\lceil1/(m_fc_1)\rceil+2$ stopped cylinders. Only these cylinders can
contribute to the count inside $R$. On each stopped cylinder $I_w$,
$A_i\cap I_w=Q_w(A)$. For every $J\in\D_m$,
\[
 \bigl|(\widetilde f\circ Q_w)(J)\bigr|
 \le L_fC_G|I_w|\,|J|
 \le L_fC_G2^{-(i+m)}.
\]
Thus, its projection
meets at most $\lceil L_fC_G\rceil+2$ atoms of $\D_{i+m}$.
Consequently, $f(Q_w(A))$ meets at most
$(\lceil L_fC_G\rceil+2)N_m(A)$ such atoms.
Thus one may take
\[
 B_*=|\deg f|
 \bigl(\lceil1/(m_fc_1)\rceil+2\bigr)
 \bigl(\lceil L_fC_G\rceil+2\bigr).
\]
For $i=0$, the stopping partition consists of $I_\varnothing$ and
$A_0=A$; the same bound follows directly from $\Lip\widetilde f\le L_f$.
\end{proof}

\begin{lemma}[Dynamical non-saturation]\label{lem:dynamical-non-saturation}
Let $G\in\E^{1+\alpha}$ preserve orientation, and let $\mu$ be a
$G$-invariant probability whose ergodic decomposition is concentrated
on measures of dimension at most $d_0$, where $0\le d_0<1$. If $f$ is locally
bi-Lipschitz, then $\rho=f_*\mu$ is $(D,q)$-dyadically non-saturated
for every $d_0<D<1$ and $0<q<1$.
\end{lemma}
\begin{proof}
Fix $d_0<D<1$ and $0<q<1$, and put
\(
 \zeta=\frac{D-d_0}{4}.
\)
Use the stopping partitions $\mathscr S_i$, depths $n_i$, and
constants $\lambda,c_1,B_*$ from \cref{lem:stopped-cover}.

\emph{1. Covering a set of large measure.}
For $L\ge2$ and $Q\in\D_L$, let $Q^-,Q^+$ be the adjacent atoms on
its two sides, with indices taken modulo $2^L$. Define
\[
 A_L=\bigcup\left\{Q\in\D_L:
     \mu(Q^-\cup Q\cup Q^+)\ge2^{-(d_0+\zeta)L}\right\}.
\]
By \cref{lem:nonergodic-dimension}, $\delta_\mu(x)\le d_0$ almost
everywhere. For such $x$, $\mu(B(x,2^{-L}))\ge2^{-(d_0+\zeta)L}$
for all large $L$. Since
$B(x,2^{-L})\subset Q^-\cup Q\cup Q^+$ for $x\in Q$, this gives
\[
 a_L:=\mu(A_L^c)\longrightarrow0.
\]
Each point belongs to exactly three of these unions of adjacent atoms, so
\begin{equation}\label{eq:large-measure-cover-count}
 2^{-(d_0+\zeta)L}\#\{Q\in\D_L:Q\subset A_L\}
 \le\sum_{Q\in\D_L}\mu(Q^-\cup Q\cup Q^+)=3.
\end{equation}
Thus $A_L$ is a union of at most $3\,2^{(d_0+\zeta)L}$ atoms of $\D_L$.

\emph{2. Pulling back the covering at stopping times.}
The stopping geometry is given by \eqref{eq:stopping-geometry}.
Define the retained image measure by
\[
 \rho_{i,L}^{\circ}
 =f_*\bigl(\mu|_{\{x:G^{n_i(x)}x\in A_L\}}\bigr)\le\rho.
\]
Its lost mass is exactly
\[
 1-\rho_{i,L}^{\circ}(\T)
 =\int\mathbf1_{A_L^c}(G^{n_i(x)}x)\,d\mu(x).
\]
For fixed $x$ and $n\ge1$, the equality $n_i(x)=n$ requires
\[
 \log_2\frac1{|I_{w_{n-1}(x)}|}
 <i\le
 \log_2\frac1{|I_{w_n(x)}|}.
\]
By \cref{lem:cylinder-geometry}, this half-open interval has length at most
$\log_2c_1^{-1}$, so it contains at most
$M_*:=\lceil\log_2c_1^{-1}\rceil$ integers. As $c_1\le1/2$, this bound
also covers depth zero, which occurs only for $i=0$.
Consequently, pointwise in $x$,
\[
 \sum_{i=0}^{N-1}\mathbf1_{A_L^c}(G^{n_i(x)}x)
 \le M_*\!\sum_{n=0}^{\lfloor1+N/\log_2\lambda\rfloor}
                         \mathbf1_{A_L^c}(G^nx).
\]
Invariance gives $\int\mathbf1_{A_L^c}\circ G^n\,d\mu=a_L$ for every
fixed $n$. Integration therefore yields
\begin{equation}\label{eq:stopping-defect}
 \frac1N\sum_{i=0}^{N-1}(1-\rho_{i,L}^{\circ}(\T))
 \le M_*\left(\frac1{\log_2\lambda}+\frac2N\right)a_L.
\end{equation}

\emph{3. Entropy in the target partition.}
The retained measure is concentrated on
$f(\{x:G^{n_i(x)}x\in A_L\})$.
By \eqref{eq:large-measure-cover-count} and
\cref{lem:stopped-cover}, for every $R\in\D_i$,
\begin{equation}\label{eq:retained-support-count}
 \#\{P\in\D_{i+L}:P\subset R,\ \rho_{i,L}^{\circ}(P)>0\}
 \le 3B_*2^{(d_0+\zeta)L}.
\end{equation}

For $Q\in\D_i$ with $\rho(Q)>0$, set
\[
 b_Q:=\frac{(\rho-\rho_{i,L}^{\circ})(Q)}{\rho(Q)}\in[0,1].
\]
Within $Q$, the normalized retained part occupies at most
$3B_*2^{(d_0+\zeta)L}$ depth-$L$ subatoms, by
\eqref{eq:retained-support-count}; the discarded part occupies at most
$2^L$. The mixture bound \eqref{eq:finite-mixture-entropy} therefore gives
\begin{equation}\label{eq:retained-component-entropy}
 \begin{aligned}
 H_L(\rho^Q)
 &\le b_2(b_Q)
 +(1-b_Q)\bigl((d_0+\zeta)L+\log_2(3B_*)\bigr)+b_QL\\
 &\le(d_0+\zeta+b_Q)L+\log_2(6B_*).
 \end{aligned}
\end{equation}
Zero-weight parts are omitted when $b_Q=0$ or $1$.

Choose $L$ large enough that
\[
 \frac{\log_2(6B_*)}{L}\le\zeta.
\]
Since $2\zeta=(D-d_0)/2$, \eqref{eq:retained-component-entropy} implies
\[
 h_L(\rho^Q)>D
 \quad\Longrightarrow\quad
 b_Q>D-d_0-2\zeta=\frac{D-d_0}{2}.
\]
As $\rho^{x,i}=\rho^Q$ for $x\in Q$, we therefore have
\begin{align*}
 \rho\{x:h_L(\rho^{x,i})>D\}
 &=\sum_{\substack{Q\in\D_i\\ h_L(\rho^Q)>D}}\rho(Q)\\
 &\le\frac{2}{D-d_0}
 \sum_{Q\in\D_i:\,\rho(Q)>0}\rho(Q)b_Q\\
 &=\frac{2}{D-d_0}
 \bigl(1-\rho_{i,L}^{\circ}(\T)\bigr).
\end{align*}
Averaging over $0\le i<N$ and using
\eqref{eq:stopping-defect} yields
\[
 \limsup_{N\to\infty}\frac1N\sum_{i=0}^{N-1}
 \rho\{x:h_L(\rho^{x,i})>D\}
 \le
 \frac{2M_*}{(D-d_0)\log_2\lambda}\,a_L.
\]
Since $a_L\to0$, we may choose one fixed $L$ such that the right-hand
side is smaller than $q$. Hence
\[
 \limsup_{N\to\infty}\mathcal B_{L,N}^D(\rho)\le q,
\]
which is \cref{def:non-saturation} with $m=L$.
\end{proof}

For nonempty $A$, the upper box dimension is defined by
\[
 \overline{\dim}_{\mathrm B}A=\limsup_{m\to\infty}\frac{\log_2N_m(A)}m.
\]
\begin{lemma}[Uniform non-saturation on an invariant support]
\label{lem:uniform-support}
Let $G\in\E^{1+\alpha}$ preserve orientation, let $f$ be locally
bi-Lipschitz, and let $K\subset\T$ be a nonempty compact set with
$G(K)\subset K$ and $\overline{\dim}_{\mathrm B}K<1$.
For every $\overline{\dim}_{\mathrm B}K<D<1$, there is $m\ge2$ such that
\begin{equation}\label{eq:uniform-support-nonsaturation}
 \mathcal B_{m,n}^{D}(\rho)=0\qquad(n\ge1)
\end{equation}
for every probability $\rho$ supported on $f(K)$. The same depth $m$
works for all such probabilities and every $n\ge1$.
\end{lemma}
\begin{proof}
Choose $\overline{\dim}_{\mathrm B}K<\beta<D$. There is $C\ge1$ with
$N_m(K)\le C2^{\beta m}$ for all $m\ge1$. Forward invariance gives
$K\subset\{x:G^{n_i(x)}x\in K\}$ at every scale $i$. By
\cref{lem:stopped-cover}, for every $R\in\D_i$ the set $f(K)\cap R$
meets at most $B_*C2^{\beta m}$ atoms of $\D_{i+m}$. Hence every
positive-mass component of a probability supported on $f(K)$ satisfies
\[
 H_m(\rho^R)\le\beta m+\log_2(B_*C).
\]
Fix $m$ with $\beta+m^{-1}\log_2(B_*C)\le D$. This proves
\eqref{eq:uniform-support-nonsaturation} at every scale.
\end{proof}

\subsection{Entropy growth for invariant families}
\begin{corollary}[Entropy growth for invariant families]
\label{cor:invariant-family-growth}
Let $G\in\E^1$, let $f$ be locally bi-Lipschitz, let
$\vartheta\in\Prob(\T)$, and let $t\mapsto\mu_t$ be a Borel family of
$G$-invariant probabilities for $\vartheta$-almost every $t$. Put
\[
 \bar\mu=\int\mu_t\,d\vartheta(t),\qquad
 \sigma=\int(R_t\circ f)_*\mu_t\,d\vartheta(t).
\]
Fix $0\le D<1$, $m\ge2$, and $0\le q<\kappa\le1$. If
\[
 \limsup_{n\to\infty}\mathcal B_{m,n}^{D}(f_*\bar\mu)\le q,
 \qquad
 \liminf_{n\to\infty}\frac{H_n(\vartheta)}n\ge\kappa,
\]
then there is $\varepsilon>0$, depending only on $D,m,q,\kappa$, such
that for all sufficiently large $n$,
\begin{equation}\label{eq:invariant-family-growth}
 H_n(\sigma)\ge H_n(\bar\mu)+\varepsilon n-C_f,
\end{equation}
where $C_f$ is the constant in \cref{lem:quantization}.
\end{corollary}
\begin{proof}
On $\T^2$ put $d\Gamma(t,x)=d\mu_t(x)d\vartheta(t)$ and set
$T(t,x)=t$, $Y(t,x)=f(x)$, and $Z=Y+T\pmod1$.
Then $Y_*\Gamma=f_*\bar\mu$, $T_*\Gamma=\vartheta$, and
$Z_*\Gamma=\sigma$. By \cref{lem:mi},
\[
 I_\Gamma(Y_n;T_n)\le I_\Gamma(Y_n;T)=o(n).
\]
Choose $q'=(2q+\kappa)/3$ and $\kappa'=(q+2\kappa)/3$. The hypotheses
of \cref{thm:robust-growth} hold eventually for $(Y,T)_*\Gamma$ with
$D,m,q',\kappa'$. Its constant $\varepsilon$ is independent of the
family, although the starting scale need not be. The resulting bound
$H_n(\sigma)\ge H_n(f_*\bar\mu)+\varepsilon n$, together with
\cref{lem:quantization}, proves \eqref{eq:invariant-family-growth}.
\end{proof}

\section{Zero-dimensional exceptional rotations}\label{sec:zero-proof}

Write $\mu_g$ for the unique acip of $g\in\E^{1+\alpha}$.
The key exceptional-set theorem is \cref{thm:zero}; we also record the
resulting measure dichotomy, proved in \cref{sec:acip-alignment}.

\begin{theorem}[Exceptional common probabilities]\label{thm:zero}
Let $0<\alpha<1$, let $f:\T\to\T$ be locally bi-Lipschitz, and let
$g\in\E^{1+\alpha}$. Then
\[
 E_{\mathrm{exp}}(f,g)=
 \{t\in\T:\text{some }\mu\in\M(R_t\circ f,g)\text{ satisfies }\mu\ne\mu_g\}
\]
is a nonempty $F_\sigma$ set of Hausdorff dimension zero.
\end{theorem}

\begin{theorem}[Measure dichotomy along rotations]\label{thm:rotation-dichotomy}
Let $0<\alpha<1$, let $f$ be a locally bi-Lipschitz circle map, and let
$g\in\E^{1+\alpha}$.
\begin{enumerate}[label=\textup{(\roman*)},leftmargin=2.5em]
\item If $f_*\Leb^1=g_*\Leb^1=\Leb^1$, then
\[
 \{t\in\T:\M(R_t\circ f,g)=\{\Leb^1\}\}
\]
is a dense $G_\delta$ set in $\T$.
\item If at least one of $f,g$ does not preserve $\Leb^1$, then
\[
 \{t\in\T:\M(R_t\circ f,g)=\varnothing\}
\]
is open and dense in $\T$.
\end{enumerate}
In each case, the complement of the displayed set has Hausdorff
dimension zero.
\end{theorem}

\subsection{Closed incidence and selection}
\begin{proposition}[Closed incidence and the uniqueness $G_\delta$]
\label{prop:topological-loci}
For any mapping spaces with topologies at least as strong as uniform
convergence, the condition
$\M(f,g)\cap \mathscr C\ne\varnothing$ is closed for every weak-star closed
$\mathscr C\subset\Prob(\T)$.  In particular, absence of a common probability is
open.  On any subspace where $\Leb^1$ is always common, the uniqueness set
$\M(f,g)=\{\Leb^1\}$ is a $G_\delta$.
\end{proposition}
\begin{proof}
It suffices to prove closedness in the uniform topology.
Suppose $(f_n,g_n)\to(f,g)$ uniformly and
$\mu_n\in\M(f_n,g_n)\cap\mathscr C$. Passing to a subsequence, we may
assume that $\mu_n$ converges weakly to some $\mu\in\mathscr C$.
For continuous $u$, uniform convergence of $u\circ f_n$ gives
\[
 \int u\circ f\,d\mu
 =\lim_n\int u\circ f_n\,d\mu_n
 =\lim_n\int u\,d\mu_n=\int u\,d\mu.
\]
The same holds for $g$, proving closedness.  On the common-volume
subspace, choose a metric $d_*$ for the weak topology and apply this
closedness with $\mathscr C_j=\{\mu:d_*(\mu,\Leb^1)\ge1/j\}$.  The complement of
the uniqueness set is the union of these closed incidence projections.
\end{proof}
\begin{lemma}[Selection from compact fibers]\label{lem:compact-selection}
If $\mathscr F\subset A\times Y$ is compact, $A,Y$ are compact metric spaces, and for every $t\in A$,
the fiber $\mathscr F_t$ is nonempty, then there is a Borel map $t\mapsto y_t$ with
$(t,y_t)\in \mathscr F$.
\end{lemma}
\begin{proof}
For each $n$, cover $Y$ with finitely many nonempty closed sets $C_{n,j}$
of diameter at most $2^{-n}$.  Recursively choose the least $j_n(t)$
such that $\mathscr F_t\cap\bigcap_{k\le n}C_{k,j_k(t)}\ne\varnothing$.
For each fixed finite index list, this condition is closed in $t$, since
it is a compact projection.  Induction makes the functions $j_n$ Borel.
These intersections are nested nonempty compact sets with diameters
tending to zero. Their unique common point $y_t$ is the pointwise limit of fixed
representatives of the chosen $C_{n,j_n(t)}$; hence $t\mapsto y_t$ is Borel
and $y_t\in\mathscr F_t$.
\end{proof}

\subsection{An invariant restriction with a common dimension deficit}
For the remainder of this section, $f$ is a locally bi-Lipschitz circle
map and $g\in\E^{1+\alpha}$, with $0<\alpha<1$.

\begin{lemma}[Measurable deficit restriction]\label{lem:restrict}
Let $\vartheta\in\Prob(\T)$ and let $t\mapsto\mu_t$ be a Borel family
such that, for $\vartheta$-almost every $t$,
\[
 (R_t\circ f)_*\mu_t=g_*\mu_t=\mu_t,\qquad\mu_t\ne\mu_g.
\]
Then there exist a probability $\vartheta'\le C\vartheta$, a Borel family of
common invariant probabilities $\mu'_t$ for $\vartheta'$-almost every
$t$, and $d_0<1$, such that the $G=g^2$-ergodic decomposition of
$\bar\mu'=\int\mu'_t\,d\vartheta'(t)$ is concentrated on measures of
dimension at most $d_0$.
\end{lemma}
\begin{proof}

Put $G=g^2$, so $\mu_G=\mu_g$ by
\cref{prop:acip}, and let $d$ be the Borel dimension
function from \cref{lem:universal-dimension}.
Write $\bar\mu=\int\mu_t\,d\vartheta(t)$.
Since $\mu_t\ne\mu_G$, the final assertion of
\cref{lem:nonergodic-dimension} gives
$\mu_t\{d<1\}>0$ for $\vartheta$-almost every $t$.
Hence we may choose $d_0<1$ such that
\[
 A=\{d\le d_0\},\qquad c_0=\bar\mu(A)>0.
\]
For $\vartheta$-almost every $t$,
\eqref{eq:universal-dimension-function},
\cref{lem:dimension-levels}, and invariance imply
$F^{-1}A=A\pmod{\mu_t}$ for both common generators $F$.
Hence $\mu_t|_A$ remains invariant under both generators.

Set
\[
 a(t)=\mu_t(A),\qquad
 d\vartheta'(t)=\frac{a(t)}{c_0}\,d\vartheta(t),\qquad
 \mu'_t=\frac{\mu_t|_A}{a(t)}\quad(a(t)>0),
\]
and put $\mu'_t=\mu_G$ when $a(t)=0$.
Then $\vartheta'$ is a probability with
$\vartheta'\le c_0^{-1}\vartheta$, and $t\mapsto\mu'_t$ is Borel,
with $\mu'_t$ a common invariant probability for $\vartheta'$-almost every $t$.
Moreover,
\[
 \bar\mu'=\int\mu'_t\,d\vartheta'(t)
          =c_0^{-1}\bar\mu|_A.
\]
This measure is $G$-invariant and gives full mass to $A$.
By \eqref{eq:universal-dimension-function}, its $G$-ergodic
components therefore have dimension at most $d_0$.
\end{proof}

\subsection{Proof of the non-acip theorem}
\begin{proof}[Proof of \cref{thm:zero}]
Fix a metric $d_*$ on $\Prob(\T)$ inducing the weak topology.  The sets
\[
 E_j=\{t:\exists\mu\in\M(R_t\circ f,g),\ d_*(\mu,\mu_g)\ge1/j\}
\]
are compact by \cref{prop:topological-loci} and compactness of the measure
coordinate.  Their union is $E_{\mathrm{exp}}$.
Suppose $\hdim E_{\mathrm{exp}}>0$.  Some $E_j$ then has positive
Hausdorff dimension.  Choose $0<\kappa<\min\{1,\hdim E_j\}$.
Cover $\T$ by finitely many closed arcs of length less than $1/2$.
Some intersection with $E_j$ has dimension greater than $\kappa$.
Identify that compact intersection with a subset of $\R$ and apply
Frostman's lemma \cite[Theorem~8.8]{Mattila1995}. This gives a
$\kappa$-Frostman probability $\vartheta$ supported on $E_j$.  
\Cref{lem:compact-selection} gives a Borel choice $t\mapsto\mu_t$ on
$E_j$; extend it by $\mu_g$ outside $E_j$.

Apply \cref{lem:restrict}, and replace $\vartheta,\mu_t$ by the restricted
objects.  The new parameter probability remains $\kappa$-Frostman because
its density with respect to the original one is bounded.  The $G=g^2$-ergodic decomposition of the invariant barycenter
$\bar\mu=\int\mu_t\,d\vartheta(t)$ is now concentrated on measures of
dimension at most a fixed $d_0<1$.
Frostman's bound gives $\vartheta(Q)\le C_\vartheta2^{-\kappa n}$ for
$Q\in\D_n$, hence
\begin{equation}\label{eq:frostman-entropy}
 H_n(\vartheta)
 =\sum_Q\vartheta(Q)\log_2\frac1{\vartheta(Q)}
 \ge\kappa n-\log_2C_\vartheta.
\end{equation}
Take $D=(1+d_0)/2$ and $q=\kappa/2$. By
\cref{lem:dynamical-non-saturation}, $f_*\bar\mu$ is
$(D,q)$-dyadically non-saturated. Fix a witnessing depth $m$.
Apply \cref{cor:invariant-family-growth} to this $G$-invariant family.
Common invariance gives
\[
 \sigma=\int(R_t\circ f)_*\mu_t\,d\vartheta(t)
        =\int\mu_t\,d\vartheta(t)=\bar\mu.
\]
Thus \eqref{eq:invariant-family-growth} becomes
$H_n(\bar\mu)\ge H_n(\bar\mu)+\varepsilon n-C_f$ for all sufficiently
large $n$, a contradiction.
Finally, choose a fixed point $p$ of $g$ and set $t_*=p-f(p)\pmod1$.
Then the Dirac measure $\delta_p$ is common to $R_{t_*}\circ f$ and $g$,
and differs from the non-atomic $\mu_g$.
Thus $E_{\mathrm{exp}}$ is nonempty and its Hausdorff dimension is exactly
zero.
\end{proof}

\subsection{Alignment of the acip and the dichotomy}\label{sec:acip-alignment}
\begin{lemma}[Alignment of the acip]\label{lem:acip-alignment}
Put $\mathscr A(f,g)=\{t:(R_t)_*f_*\mu_g=\mu_g\}$.
If both maps preserve $\Leb^1$, this is the whole circle.  Otherwise it
is finite.
\end{lemma}
\begin{proof}
If $\mu_g=\Leb^1$, the equality is equivalent to $f_*\Leb^1=\Leb^1$,
independently of $t$.  If $\mu_g\ne\Leb^1$, some nonzero integer $k$ has
$\widehat\mu_g(k)\ne0$: otherwise agreement on trigonometric polynomials
and their uniform density in $C(\T)$ would identify the measures.
The alignment condition implies
\[
 e^{-2\pi ikt}\widehat{f_*\mu_g}(k)=\widehat\mu_g(k).
\]
There are no solutions if the left coefficient vanishes, and at most
$|k|$ solutions otherwise.  This proves the claim.
\end{proof}

\begin{proof}[Proof of \cref{thm:rotation-dichotomy}]
By \cref{thm:zero}, outside $E_{\mathrm{exp}}$ any common probability must
be $\mu_g$.  If both maps preserve $\Leb^1$, Lebesgue measure is common at every
parameter and $\mu_g=\Leb^1$.  The uniqueness set is therefore exactly
$\T\setminus E_{\mathrm{exp}}$, a dense $G_\delta$ whose complement has
Hausdorff dimension zero.

Otherwise,
\[
 \{t\in\T:\M(R_t\circ f,g)\ne\varnothing\}
 = E_{\mathrm{exp}}(f,g)\cup\mathscr A(f,g).
\]
By \cref{thm:zero} and \cref{lem:acip-alignment}, this union is
nonempty and has Hausdorff dimension zero. It is closed by
\cref{prop:topological-loci}, so its complement is open and dense.
\end{proof}
\section{Common invariant compact sets}\label{sec:compact-proof}
In this section $f$ is locally bi-Lipschitz, $g\in\E^{1+\alpha}$,
$F_t=R_t\circ f$, and $G=g^2$. Thus $G$ preserves orientation.
For a nonempty compact set $K$ with $G(K)\subset K$, write
\[
 \M_G(K)=\{\eta\in\Prob(\T):G_*\eta=\eta,\ \eta(K)=1\},\qquad
 \chi(\eta)=\int\log_2G'\,d\eta.
\]
The main goal is to prove the following theorem:
\begin{theorem}[Exceptional parameters for nonminimality]\label{thm:compact-zero}
Let $0<\alpha<1$, let $f:\T\to\T$ be locally bi-Lipschitz, and let
$g\in\E^{1+\alpha}$. Then
\[
 E_{\mathrm{set}}(f,g)=
 \left\{t\in\T:
 \begin{array}{l}
 \text{there exists a nonempty compact }K\subsetneq\T\text{ with}\\
 (R_t\circ f)(K)\subset K\text{ and }g(K)\subset K
 \end{array}\right\}
\]
is a nonempty $F_\sigma$ set of Hausdorff dimension zero.
In particular, the parameters $t$ for which
$\langle R_t\circ f,g\rangle$ acts minimally form a dense $G_\delta$
set in $\T$.
\end{theorem}

\subsection{Dimensions of invariant compact sets}
\begin{proposition}[Dimension and invariant probabilities]
\label{prop:compact-dimension}
For every nonempty compact $G$-forward invariant set $K$,
\begin{equation}\label{eq:compact-variational-dimension}
 \hdim K=\overline{\dim}_{\mathrm B}K
 =\max_{\eta\in\M_G(K)}\frac{h_\eta(G)}{\chi(\eta)}.
\end{equation}
The maximum is attained by an ergodic probability. If $K\ne\T$, the
common value is strictly less than one.
\end{proposition}
\begin{proof}
Apply the theorem of Gatzouras--Peres
\cite[Theorem~1(i),(ii)]{GatzourasPeres1997} to the conformal expanding
map $G$, with the whole circle as the ambient repeller.
The theorem applies to arbitrary compact forward invariant subsets
of that repeller. It gives equality of Hausdorff and box dimensions
and an ergodic invariant probability of full dimension. By
\cref{lem:nonergodic-dimension}, the dimension of an ergodic
$\eta\in\M_G(K)$ is $h_\eta(G)/\chi(\eta)$. For a nonergodic
$\eta\in\M_G(K)$, its ergodic components are supported on $K$, and
\[
 \frac{h_\eta(G)}{\chi(\eta)}
 \le\hdim K.
\]
This proves
\eqref{eq:compact-variational-dimension}.
If a proper $K$ had dimension one, a maximizing probability would
satisfy $h_\eta(G)=\chi(\eta)$ and hence equal $\mu_G$ by
\cref{prop:acip}. This contradicts the full support of $\mu_G$.
\end{proof}
The following lemma shows that the fixed dynamics prevents the compact union from gaining dimension beyond its largest fiber.
\begin{lemma}[Compact families of invariant sets]
\label{lem:compact-family-dimension}
Let $A$ be a nonempty compact metric space, and let
$\mathscr K\subset A\times\T$ be a compact set whose fibers $K_t$,
$t\in A$, are nonempty and $G$-forward invariant.
Then $t\mapsto\hdim K_t$ is upper semicontinuous, and
\begin{equation}\label{eq:compact-union-dimension}
 \hdim\bigcup_{t\in A}K_t
 =\overline{\dim}_{\mathrm B}\bigcup_{t\in A}K_t
 =\max_{t\in A}\hdim K_t.
\end{equation}
\end{lemma}
\begin{proof}
Since $G$ is positively expansive, $\eta\mapsto h_\eta(G)$ is upper
semicontinuous on invariant probabilities: at each $\eta$, choose a
finite partition $\mathscr P$ of sufficiently small diameter with
$\eta$-null boundary, and use
$h_\xi(G)=\inf_k k^{-1}H_\xi(\mathscr P^k)$ and continuity of each
refinement entropy at $\eta$. Since $\chi$ is
continuous and bounded away from zero, $h_\eta(G)/\chi(\eta)$ is also
upper semicontinuous.

The set
\[
 \mathscr F=\{(t,\eta):t\in A,\ \eta\in\M_G(K_t)\}
\]
is compact. To see the support condition under limits, if
$(t_j,\eta_j)\to(t,\eta)$ with $\eta_j(K_{t_j})=1$, then
$\delta_{t_j}\otimes\eta_j\to\delta_t\otimes\eta$, and these
probabilities are supported on the closed set $\mathscr K$.
Invariance is closed as well. Choosing maximizing measures in
\eqref{eq:compact-variational-dimension} along any convergent sequence
of parameters and passing to a subsequence proves upper
semicontinuity of $t\mapsto\hdim K_t$.

The union $K_A=\bigcup_{t\in A}K_t$ is compact and $G$-forward invariant by definition.
Choose a full-dimensional ergodic probability $\eta\in\M_G(K_A)$ and
an $\eta$-generic point $x\in K_A$. There is $t\in A$ with $x\in K_t$.
All empirical measures of $x$ are supported on this closed forward
invariant fiber, so $\eta(K_t)=1$. Therefore
\[
 \hdim K_A=\dim\eta\le\hdim K_t\le\hdim K_A.
\]
Together with \cref{prop:compact-dimension}, this proves
\eqref{eq:compact-union-dimension}.
\end{proof}

\subsection{Selecting invariant probabilities with a dimension lower bound}
\begin{lemma}[Dimension lower bounds in invariant families]
\label{lem:compact-dimension-selection}
Under the hypotheses of \cref{lem:compact-family-dimension}, suppose
$\hdim K_t\ge a$ for every $t\in A$, where $0\le a\le1$.
There is a Borel choice $t\mapsto\mu_t\in\M_G(K_t)$ such that, for
every $\vartheta\in\Prob(A)$, the barycenter
$\bar\mu=\int\mu_t\,d\vartheta(t)$ satisfies
\begin{equation}\label{eq:compact-input-entropy}
 \delta_{\bar\mu}(x)\ge a\quad\text{for $\bar\mu$-almost every $x$},
 \qquad
 \liminf_{n\to\infty}\frac{H_n(\bar\mu)}n\ge a.
\end{equation}
\end{lemma}
\begin{proof}
Let $d$ and $\Xi$ be as in \cref{lem:universal-dimension}, and set
\[
E_a:=\{x:d(x)\ge a\}.
\]
Consider the relation
\[
\mathscr F
:=
\bigl\{(t,\eta)\in A\times\M_G(\T):
\eta\in\M_G(K_t),\ 
h_\eta(G)\ge a\chi(\eta)\bigr\}.
\]
By \cref{prop:compact-dimension} and upper semicontinuity of entropy,
$\mathscr F$ is compact and has nonempty fibers over $A$.
Thus \cref{lem:compact-selection} gives a Borel map
\[
A\ni t\longmapsto\eta_t\in\M_G(\T)
\]
such that
\[
\eta_t\in\M_G(K_t),
\qquad
h_{\eta_t}(G)\ge a\chi(\eta_t)
\]
for every $t\in A$.

By ergodic decomposition,
\[
0\le h_{\eta_t}(G)-a\chi(\eta_t)
=
\int \chi(\Xi(x))(d(x)-a)\,d\eta_t(x).
\]
Since $\chi(\Xi(x))>0$, we have $\eta_t(E_a)>0$.
As $E_a$ is $G$-invariant, the normalized restriction
\[
\mu_t:=\frac{\eta_t|_{E_a}}{\eta_t(E_a)}
\]
is a $G$-invariant probability supported on $K_t$, and
$t\mapsto\mu_t$ is Borel.

Let $\vartheta$ be any probability measure on $A$, and let
\(
\bar\mu:=\int_A\mu_t\,d\vartheta(t).
\)
Then $\bar\mu\in\M_G(\T)$ and $\bar\mu(E_a)=1$. Hence
\cref{lem:universal-dimension} gives
\[
\delta_{\bar\mu}(x)\ge a
\qquad
\text{for }\bar\mu\text{-a.e. }x.
\]
Since $\D_n(x)\subset B(x,2^{-n})$,
\[
\begin{aligned}
\liminf_{n\to\infty}\frac{H_n(\bar\mu)}{n}
&=
\liminf_{n\to\infty}
\int
-\frac1n\log\bar\mu(\D_n(x))\,d\bar\mu(x) \\
&\ge
\int
\liminf_{n\to\infty}
-\frac1n\log\bar\mu(\D_n(x))\,d\bar\mu(x) \\
&\ge
\int\delta_{\bar\mu}(x)\,d\bar\mu(x)
\ge a,
\end{aligned}
\]
where the first inequality is Fatou's lemma.
\end{proof}
\subsection{Proof of the compact-set theorem}
\begin{proof}[Proof of \cref{thm:compact-zero}]
Fix a countable basis $\mathscr J$ of nonempty proper open arcs in
$\T$. For each $J\in\mathscr J$, put
\[
 K_t^J=\{x:w(x)\notin J\text{ for every }w\in\langle F_t,g\rangle\},
 \qquad E_J=\{t:K_t^J\ne\varnothing\}.
\]
These $K_t^J$ fibers have a compact graph, since each finite word is
continuous in $(t,x)$. Each fiber avoids $J$ and is forward invariant
under both generators. Thus $E_J$ is compact. Conversely, every
nonempty proper common forward invariant compact set avoids some
$J\in\mathscr J$ and is contained in the corresponding fiber. Hence
\begin{equation}\label{eq:compact-exception-decomposition}
 E_{\mathrm{set}}(f,g)=\bigcup_{J\in\mathscr J}E_J.
\end{equation}

Suppose $\hdim E_J>0$ and fix $0<\kappa<\hdim E_J$.
Frostman's lemma \cite[Theorem~8.8]{Mattila1995}, applied in a short
arc, gives a $\kappa$-Frostman probability $\vartheta$ on $E_J$. The union
\[
 K_J=\bigcup_{t\in E_J}K_t^J
\]
is compact as a projection of the compact graph. It is a nonempty
$G$-forward invariant set disjoint from $J$. Thus
$\overline{\dim}_{\mathrm B}K_J<1$ by \cref{prop:compact-dimension}.
Fix $\overline{\dim}_{\mathrm B}K_J<D<1$, the depth $m$ from
\cref{lem:uniform-support}, and the constant $\varepsilon>0$ from
\cref{cor:invariant-family-growth} for $D,m,q=0,\kappa$.

The function $t\mapsto\hdim K_t^J$ is Borel by
\cref{lem:compact-family-dimension}. Measurability gives
a compact $A\subset E_J$ of positive $\vartheta$-mass and $a\ge0$ with
\begin{equation}\label{eq:compact-dimension-band}
 a\le\hdim K_t^J\le a+\varepsilon/2\qquad(t\in A).
\end{equation}
Normalize $\vartheta|_A$ and retain the notation $\vartheta$. It is
still $\kappa$-Frostman, and $D,m,\varepsilon$ remain unchanged.
Choose $\mu_t\in\M_G(K_t^J)$ by
\cref{lem:compact-dimension-selection}, extend the family by $\mu_G$
outside $A$, and put
\[
 \bar\mu=\int_A\mu_t\,d\vartheta(t),\qquad
 \sigma=\int_A(F_t)_*\mu_t\,d\vartheta(t),\qquad
 K_A^J=\bigcup_{t\in A}K_t^J.
\]
Since $f_*\bar\mu$ is supported on $f(K_J)$,
\cref{lem:uniform-support}, \eqref{eq:frostman-entropy}, and
\cref{cor:invariant-family-growth} give
\[
 H_n(\sigma)\ge H_n(\bar\mu)+\varepsilon n-C_f
\]
for all large $n$.
On the other hand, forward invariance gives $\sigma(K_A^J)=1$,
so $H_n(\sigma)\le\log_2N_n(K_A^J)$. By
\eqref{eq:compact-input-entropy}, \cref{lem:compact-family-dimension},
and \eqref{eq:compact-dimension-band},
\[
 \begin{aligned}
 a+\varepsilon
 &\le\liminf_{n\to\infty}\frac{H_n(\sigma)}n
 \le\limsup_{n\to\infty}\frac{H_n(\sigma)}n\\
 &\le\overline{\dim}_{\mathrm B}K_A^J
 \le a+\varepsilon/2,
 \end{aligned}
\]
a contradiction. Therefore every $E_J$ has Hausdorff dimension zero, and so does $E_{\mathrm{set}}$.

Choose a fixed point $p$ of $g$ and set $t_*=p-f(p)\pmod1$.
Then the singleton $\{p\}$ is a common invariant set.
Hence $E_{\mathrm{set}}$ is a nonempty $F_\sigma$ set of Hausdorff
dimension zero, so its complement is a dense $G_\delta$ set.
Since each semigroup orbit closure is nonempty, compact, and forward
invariant under both generators, this complement is precisely the set
of minimal parameters.
\end{proof}

\begin{proof}[Proof of \cref{thm:rotation-rigidity,rem:rotation-parameters}]
By decreasing $\alpha$ if necessary, we may assume $0<\alpha<1$.
\Cref{thm:compact-zero} and \cref{thm:rotation-dichotomy} give the two
assertions of \cref{rem:rotation-parameters}, respectively. They also
show that the complements of the two parameter sets have Hausdorff
dimension zero. We take $E(f,g)$ to be the union of these complements.
It is $F_\sigma$ and contains the nonempty set $E_{\mathrm{set}}(f,g)$.
\end{proof}

\section{Genericity in spaces of expanding maps}\label{sec:generic}

Our $C^1$ conclusions follow by smooth
approximation, including within the Lebesgue-preserving slice.

\begin{lemma}[Smooth approximation]
\label{lem:smooth-density}
Fix an integer $r\ge1$. The following statements hold with signed
degree preserved.
\begin{enumerate}[label=\textup{(\roman*)},leftmargin=2.5em]
\item The space $\E^\infty=\bigcap_{j\ge1}\E^j$ is dense in $\E^r$ for
the $C^r$ topology.
\item The space
$\E^\infty(\Leb^1)=\{F\in\E^\infty:F_*\Leb^1=\Leb^1\}$ is dense in
$\E^r(\Leb^1)$ for the relative $C^r$ topology.
\end{enumerate}
\end{lemma}

\begin{proof}
Part~\textup{(i)} follows from standard smooth approximation
\cite[Chapter~2, Theorem~2.6]{Hirsch1976}. Part~\textup{(ii)} follows
similarly from the classical Jacobian characterization of
Lebesgue-preserving endomorphisms \cite{ParryWalters1972}, by smoothing
the inverse branches while preserving the volume constraint.
\end{proof}

\begin{proof}[Proof of \cref{thm:generic-rigidity}]
Minimality is a $G_\delta$ condition in both spaces. Fix a countable
basis of nonempty proper open arcs in $\T$. For each such arc $J$,
the set of pairs admitting a nonempty common forward invariant
compact set disjoint from $J$ is closed under uniform convergence,
by passage to a Hausdorff limit. The nonminimal pairs form the union
of these closed sets.

On the Lebesgue-preserving slice, the uniqueness condition
$\M(f,g)=\{\Leb^1\}$ is also a $G_\delta$ by
\cref{prop:topological-loci}.

Choose $(f_0,g_0)$ in any nonempty open set. When $r=1$,
\cref{lem:smooth-density} allows us to choose both maps to be smooth.
In every case, $g_0\in\E^{1+\alpha}$ for some $0<\alpha<1$. All sufficiently small rotations
$(R_t\circ f_0,g_0)$ remain in the open set and in the
Lebesgue-preserving slice. By \cref{thm:rotation-rigidity}, arbitrarily
small $t$ give both uniqueness and minimality. This proves density and
hence part~\textup{(i)}.

In the full space, absence of a common probability is open by
\cref{prop:topological-loci}. {Given a nonempty open set, choose a pair
$(f_0,g_0)$ in it as above.} If both maps preserve $\Leb^1$, replace $f_0$ by
$\psi_\varepsilon\circ f_0$, where
\[
 \psi_\varepsilon(x)=x+\varepsilon\sin(2\pi x)\pmod1,
 \qquad 0<|\varepsilon|<(2\pi)^{-1}.
\]
For sufficiently small $\varepsilon$, the resulting pair remains in the open set, and
its first component fails to preserve $\Leb^1$, since an orientation-preserving circle
diffeomorphism preserves $\Leb^1$ only when its derivative is
identically one.

In either case, at least one map now fails to preserve $\Leb^1$.
By \cref{thm:rotation-rigidity}, an arbitrarily small rotation of the
first map gives both minimality and absence of a common invariant
probability. This proves part~\textup{(ii)}.
\end{proof}

\section{Proof of the affine rotation proposition}
\label{app:affine-rotation-family}

We use the notation of \cref{subsec:affine-pairs}. Thus
$F_t(x)=2x+t\pmod1$ and $n(t)$ is the least positive integer $n$
such that $2nt=0$ in $\T$, or $\infty$ if no such integer exists.

The affine maps satisfy
\begin{equation*}
 T_3\circ F_t=R_{2t}\circ F_t\circ T_3.
\end{equation*}
Consequently, every $\mu\in\M(F_t,T_3)$ satisfies
\begin{equation}\label{eq:rotation-invariance-2t}
 \mu=(T_3\circ F_t)_*\mu
     =(R_{2t})_*(F_t\circ T_3)_*\mu
     =(R_{2t})_*\mu.
\end{equation}
If $n(t)=\infty$, the subgroup generated by $2t$ is dense in $\T$.
Weak-star continuity of the rotation action then makes $\mu$ invariant
under every rotation, so $\mu=\Leb^1$.

Suppose next that $n(t)=n<\infty$.  The subgroup generated by $2t$ is
\[
 \T[n]=\left\{\frac jn:0\le j<n\right\},
\]
and \eqref{eq:rotation-invariance-2t} makes $\mu$ invariant under all
rotations by elements of $\T[n]$. Therefore
\begin{equation}\label{eq:torsion-fourier-support}
 \widehat\mu(k)\ne0\quad\Longrightarrow\quad n\mid k.
\end{equation}
The two invariance equations also give
\begin{equation}\label{eq:affine-fourier-invariance}
 \widehat\mu(k)=e^{-2\pi ikt}\widehat\mu(2k),
 \qquad
 \widehat\mu(k)=\widehat\mu(3k).
\end{equation}
Suppose $\gcd(n,6)>1$ and $\mu\ne\Leb^1$. Choose the least integer
$k\ge1$ with $\widehat\mu(k)\ne0$. By
\eqref{eq:torsion-fourier-support}, $n\mid k$, so a prime
$p\in\{2,3\}$ dividing $n$ also divides $k$. But
\eqref{eq:affine-fourier-invariance} gives
\[
 |\widehat\mu(k/p)|=|\widehat\mu(k)|>0,
\]
contradicting the minimal choice of $k$. Thus $\mu=\Leb^1$. Since $\Leb^1$ is invariant
under both maps for every $t$, this proves
\cref{prop:affine-rotation-classification}\textup{(i)}.

Fix $t\in\mathscr E_{\mathrm{aff}}$ and write $n=n(t)$ and $c=nt$.
Then $2c=0$ in $\T$. The degree-$n$ affine map
\[
 q_t(x)=nx+c\pmod1
\]
has the $\T[n]$-orbits as its fibers.  Direct calculation gives
\begin{equation}\label{eq:affine-quotient-identities}
 q_t\circ F_t=T_2\circ q_t,
 \qquad
 q_t\circ T_3=T_3\circ q_t.
\end{equation}
Indeed, $q_t(F_tx)=2nx+2c=T_2(q_tx)$ and
$q_t(T_3x)=3nx+c=3nx+3c=T_3(q_tx)$.

For $\nu\in\Prob(\T)$, define the uniform lift
\begin{equation*}
 \mathcal L_t\nu
 =\int_{\T}u_{t,y}\,d\nu(y),
 \qquad
 u_{t,y}=\frac1n\sum_{q_t(x)=y}\delta_x.
\end{equation*}
The fiber averages of continuous functions are continuous. For arbitrary
$\nu,\mu\in\Prob(\T)$, the definition gives
\begin{equation}\label{eq:uniform-lift-inverse}
 (q_t)_*\mathcal L_t\nu=\nu,\qquad
 \mathcal L_t(q_t)_*\mu
   =\frac1n\sum_{j=0}^{n-1}(R_{j/n})_*\mu.
\end{equation}
Every uniform lift is $\T[n]$-invariant. Conversely,
$\mathcal L_t(q_t)_*\mu=\mu$ whenever $\mu$ is $\T[n]$-invariant.

It remains to check common invariance of the lift.  For every $j\in\Z$,
\[
 F_t\left(x+\frac jn\right)=F_t(x)+\frac{2j}{n},
 \qquad
 T_3\left(x+\frac jn\right)=T_3(x)+\frac{3j}{n}.
\]
Since $\gcd(n,6)=1$, each map sends an entire $q_t$-fiber bijectively onto
the corresponding target fiber.  Together with
\eqref{eq:affine-quotient-identities}, this gives
\[
 (F_t)_*u_{t,y}=u_{t,T_2y},\qquad
 (T_3)_*u_{t,y}=u_{t,T_3y}.
\]
Integrating yields
\begin{equation*}
 (F_t)_*\mathcal L_t\nu=\mathcal L_t\bigl((T_2)_*\nu\bigr),
 \qquad
 (T_3)_*\mathcal L_t\nu=\mathcal L_t\bigl((T_3)_*\nu\bigr).
\end{equation*}
Thus $\mathcal L_t$ sends $\M(T_2,T_3)$ into $\M(F_t,T_3)$.
Every measure in the latter set is $\T[n]$-invariant by
\eqref{eq:rotation-invariance-2t}. Together with
\eqref{eq:affine-quotient-identities} and
\eqref{eq:uniform-lift-inverse}, this proves that
\begin{equation*}
 (q_t)_*:\M(F_t,T_3)\longrightarrow\M(T_2,T_3)
\end{equation*}
is an affine bijection with inverse $\mathcal L_t$. Both spaces are
compact, so this continuous bijection is a homeomorphism.

The map $q_t$ preserves $\Leb^1$, so $\Phi_t(\Leb^1)=\Leb^1$.
Moreover, for any probability $\mu$ and $\nu=(q_t)_*\mu$,
\[
 \nu(\{y\})=\sum_{q_t(x)=y}\mu(\{x\}).
\]
Finiteness of each fiber shows that $\mu$ is atomless if and only if $\nu$
is atomless. This proves the corresponding assertion in
\cref{prop:affine-rotation-classification}\textup{(ii)}.

Fix $\mu\in\M(F_t,T_3)$ and put $\nu=(q_t)_*\mu$.
For $a=2,3$, let $\mathscr A_{a,N}$ be the standard partition into
$a^N$ half-open arcs with endpoints $j/a^N$. Since it is the $N$-fold
dynamical refinement of the generating partition $\mathscr A_{a,1}$,
\begin{equation}\label{eq:affine-adic-entropy}
 h_\eta(T_a)=\lim_{N\to\infty}\frac1N
                    H_\eta(\mathscr A_{a,N})
\end{equation}
for every $T_a$-invariant probability $\eta$. The equal-arc version of
\cref{lem:quantization}, applied to $q_t$ and $R_t$, gives
\[
 \begin{aligned}
 H_\nu(\mathscr A_{2,N})
   &=H_{(R_t)_*\mu}(\mathscr A_{2,N})+O_t(1),\\
 H_\nu(\mathscr A_{3,N})
   &=H_\mu(\mathscr A_{3,N})+O_t(1),
 \end{aligned}
\]
with errors bounded independently of $N$. Since
$R_t\circ F_t=T_2\circ R_t$, we have
$h_\mu(F_t)=h_{(R_t)_*\mu}(T_2)$. Dividing by $N$ and applying
\eqref{eq:affine-adic-entropy} proves
\eqref{eq:affine-entropy-preservation}.

Finally, $\mathscr E_{\mathrm{aff}}\subset\mathbb Q/\mathbb Z$, so it is
countable. For every $m\ge1$, we have
$\T[6m+1]\subset\mathscr E_{\mathrm{aff}}$, since the order of $2t$
divides $6m+1$ for $t\in\T[6m+1]$. These grids have mesh tending to
zero, proving density. At every exceptional parameter, the probability
\[
 \mathcal L_t\delta_0
 =\frac1{n(t)}\sum_{q_t(x)=0}\delta_x
\]
is invariant under both generators and is distinct from $\Leb^1$.
Together with \cref{prop:affine-rotation-classification}\textup{(i)},
this proves that
$\mathscr E_{\mathrm{aff}}$ is exactly the exceptional set, and completes
the proof of \cref{prop:affine-rotation-classification}.

\paragraph{\textit{Minimality.}}
We verify \eqref{eq:affine-nonminimality}. If $t=p/q\pmod1$, the
finite set $K_q=\{j/q:0\le j<q\}$ is forward invariant under $F_t$
and $T_3$, so the action is not minimal.

Suppose $t$ is irrational. In Dayan--Ganguly--Weiss
\cite[Theorem~1]{DayanGangulyWeiss2024}, take
$D_1=2$, $D_2=3$, $\alpha_1=t$, and $\alpha_2=0$.
Their translation condition holds because
$(1-D_1)\alpha_2-(1-D_2)\alpha_1=2t$ generates a dense subgroup of
$\T$. Thus $\Leb^1$ is the unique probability fixed by
\[
 P_t\nu=\tfrac12(F_t)_*\nu+\tfrac12(T_3)_*\nu.
\]
If $K$ is a nonempty common forward invariant compact set, take $x\in K$
and set
\(
 \nu_N=\frac1N\sum_{j=0}^{N-1}P_t^j\delta_x.
\)
Every $\nu_N$ is supported on $K$. The compactness of $\Prob(\T)$ and weak continuity of
$P_t$ show that any weak subsequential limit is a probability supported
on $K$ and fixed by $P_t$. It must equal $\Leb^1$, so $K=\T$.
This proves \eqref{eq:affine-nonminimality}.

\appendix
\section{The expansion hypothesis on the fixed map}
\label{app:nonexpanding-obstruction}

The expansion assumption on the fixed generator $g$ in
\cref{thm:rotation-rigidity} cannot be dropped, even when the moving
map is expanding.

\begin{proposition}[A nonexpanding obstruction]
There are smooth degree-two circle maps $f,g$ with
$\inf f'>1$, $\inf g'=1$, $f_*\Leb^1=\Leb^1$, and
$g_*\Leb^1\ne\Leb^1$ such that $R_t\circ f$ and $g$ have a common
fixed point for every $t$ in a nondegenerate interval. For each such
$t$, $\M(R_t\circ f,g)\ne\varnothing$ and the action of
$\langle R_t\circ f,g\rangle$ is not minimal.
\end{proposition}

\begin{proof}
Take $f=T_2:x\mapsto2x\pmod1$, and fix a nondegenerate closed interval
$\widetilde I\subset(0,1)$.  Choose a nonnegative smooth $1$-periodic
function $\phi$, supported in the complement of a neighborhood of
$\widetilde I+\Z$, such that
\[
 \int_0^1\phi(s)\,ds=1.
\]
Fix $x_0\in\widetilde I$ and define
\[
 \widetilde g(x)=x+\int_{x_0}^x\phi(s)\,ds.
\]
Then $\widetilde g(x+1)=\widetilde g(x)+2$ and
$\widetilde g'=1+\phi\ge1$, so this is a lift of a smooth degree-two
circle map $g$. Since $\phi=0$ on $\widetilde I$, we have $\inf g'=1$ and
\[
 g(x)=x\qquad(x\in I),
\]
where $I\subset\T$ is the projection of $\widetilde I$.  Since $g$
has degree two and fixes $I$ pointwise, the inverse image of every nonempty
open arc $U\Subset\operatorname{int}I$ contains $U$ and a disjoint
nonempty open set.  Hence $\Leb^1(g^{-1}U)>\Leb^1(U)$, so
$g_*\Leb^1\ne\Leb^1$.

Set $J=-I$, which is again a nondegenerate interval.  For each $t\in J$,
choose $x\in I$ with $t=-x$ in $\T$.  Then
\[
 (R_t\circ f)(x)=2x+t=x,
 \qquad
 g(x)=x.
\]
Hence $\delta_x\in\M(R_t\circ f,g)$ and $\{x\}$ is a proper common
invariant set.
\end{proof}

\section{An uncountable zero-dimensional exceptional set}
\label{app:uncountable-exceptions}

We first isolate the parameters at which an atomic common probability
can occur.
\begin{lemma}[Countably many atomic parameters]\label{lem:atomic-parameters}
Let $f,g:\T\to\T$ be continuous and suppose the periodic-point set
$\operatorname{Per}(g)$ is countable. Then
\[
 E_{\mathrm{at}}(f,g):=\{t:\text{some }\mu\in\M(R_t\circ f,g)
                           \text{ has an atom}\}
\]
is countable. More precisely,
\begin{equation*}
 E_{\mathrm{at}}(f,g)
 \subset\{y-f(x):x,y\in\operatorname{Per}(g)\}.
\end{equation*}
\end{lemma}
\begin{proof}
Let $\mu\in\M(R_t\circ f,g)$ have an atom. Its maximal atom mass $m>0$
is attained since there are only finitely many atoms above any fixed
positive threshold. Let $K$ be the nonempty finite set of atoms of mass
$m$. For either common generator $F$, invariance gives
$\mu\{Fx\}\ge\mu\{x\}=m$ for $x\in K$, so $F(K)\subset K$.
Two distinct points of $K$ cannot share an image, whose mass would then
be at least $2m$. Thus both generators permute $K$, and
$K\subset\operatorname{Per}(g)$. Choosing $x\in K$ and
$y=(R_t\circ f)(x)\in K$ gives $t=y-f(x)$, proving the inclusion.

For $g\in\E^1$, its periodic-point set is countable: for each
$n$, a lift of $g^n$ minus the identity is strictly monotone with a bounded
range on $[0,1]$, and hence has only finitely many integer level sets.
\end{proof}

The exceptional set in \cref{thm:zero} need not be countable, even for
$C^\infty$ expanding maps of degree two.

\begin{proposition}
Let $T_2(x)=2x\pmod1$. There exists a degree-two map
$f\in C^\infty(\T,\T)$ with $\inf_\T f'>1$ and
$f_*\Leb^1\ne\Leb^1$ such that
\[
 E=\{t\in\T:\M(R_t\circ f,T_2)\ne\varnothing\}
\]
is compact, uncountable, and of Hausdorff dimension zero.
Moreover, there is a Cantor set $P\subset E$ such that for every
$t\in P$ the action of $\langle R_t\circ f,T_2\rangle$ is not minimal
and every common invariant probability is atomless. The latter property
holds for all but countably many $t\in E$.
The map $f$ can be chosen arbitrarily close to $T_2$ in the
$C^\infty$ topology.
\end{proposition}

\begin{proof}
\emph{1. Disjoint invariant compact sets.}
The symbolic construction uses the classical mechanical sequences of
Morse--Hedlund \cite{MorseHedlund1940}; Bullett--Sentenac
\cite{BullettSentenac1994} study their ordered binary orbits.
Let $\Omega=\{0,1\}^{\N}$ and define
\[
 a_\omega=\frac13+\frac23\sum_{n\ge1}\omega_n3^{-n}
 \qquad(\omega\in\Omega).
\]
The map $\omega\mapsto a_\omega$ is continuous and injective: if two
codes first differ at $k$, then
\[
 |a_\omega-a_{\omega'}|
 \ge\frac23\left(3^{-k}-\sum_{n>k}3^{-n}\right)
 =3^{-k-1}.
\]
For $\omega\in\Omega$, let $X_\omega\subset\{0,1\}^{\N_0}$ consist of
the sequences $s=(s_j)_{j\ge0}$ such that
\begin{equation}\label{eq:uce-balance}
 \left|\sum_{r=j}^{j+N-1}s_r-Na_\omega\right|\le1
 \qquad(j\ge0,\ N\ge1).
\end{equation}
The sequence
\[
 s_j=\lfloor(j+1)a_\omega\rfloor-\lfloor ja_\omega\rfloor
\]
belongs to $X_\omega$, since
\[
 \sum_{r=j}^{j+N-1}s_r-Na_\omega
 =\{ja_\omega\}-\{(j+N)a_\omega\}\in(-1,1).
\]
Thus $X_\omega$ is nonempty; it is also closed and invariant under the
left shift $\sigma$.

Under the coding
\[
 \pi(s)=\sum_{j\ge0}s_j2^{-j-1}\pmod1,
 \qquad K_\omega=\pi(X_\omega),
\]
we have $T_2\circ\pi=\pi\circ\sigma$, so each $K_\omega$ is compact and
$T_2(K_\omega)\subset K_\omega$. No sequence in any $X_\omega$ contains
$0000$ or $1111$, since such a block would have discrepancy at least
\[
 \min\{4a_\omega,4(1-a_\omega)\}\ge\frac43>1.
\]
Hence these sequences are not eventually constant, and $\pi$ is
injective on $\bigcup_\omega X_\omega$. Moreover,
\eqref{eq:uce-balance} gives
\[
 \lim_{N\to\infty}\frac1N\sum_{j=0}^{N-1}s_j=a_\omega,
\]
so the sets $K_\omega$ are pairwise disjoint.

The set
\[
 \{(\omega,s):s\in X_\omega\}
\]
is closed in the compact product
$\Omega\times\{0,1\}^{\N_0}$; hence
\[
 K:=\bigcup_{\omega\in\Omega}K_\omega
\]
is compact. Also, $K$ contains no dyadic point, and in particular
$0,1/2\notin K$.

\emph{2. A smooth function separating the fibers.}
For $n\ge1$ and $i\in\{0,1\}$, set
\[
 K_{n,i}=\bigcup_{\omega_n=i}K_\omega.
\]
For each $n$, the compact sets $K_{n,0}\cup\{0,1/2\}$ and $K_{n,1}$
are disjoint. Choose
$\chi_n\in C^\infty(\T,[0,1])$ which vanishes on a neighborhood of
$K_{n,0}\cup\{0,1/2\}$ and equals one on a neighborhood of $K_{n,1}$.

Choose $c_n>0$ recursively so that
\(
 c_{n+1}\le c_n/4
\)
and
\[ 
 c_n
 \max\left\{1,\max_{0\le r\le n}\|\chi_n^{(r)}\|_\infty\right\}
 \le2^{-n-4}.
\]
Then
\[
 u:=\sum_{n\ge1}c_n\chi_n
\]
belongs to $C^\infty(\T)$, since the series obtained by differentiating
any fixed number of times converges uniformly. Moreover,
\[
 0\le u\le\frac1{16},\qquad
 \|u'\|_\infty\le\frac1{16},\qquad
 u(0)=u(1/2)=0.
\]
For every $\omega\in\Omega$,
\begin{equation}\label{eq:uce-plateau}
 u|_{K_\omega}=t_\omega,
 \qquad
 t_\omega:=\sum_{n\ge1}c_n\omega_n.
\end{equation}
Since $c_{n+1}\le c_n/4$,
\[
 \sum_{n>k}c_n\le\frac13c_k.
\]
Thus, if $\omega,\omega'$ first differ at $k$,
\[
 |t_\omega-t_{\omega'}|
 \ge c_k-\sum_{n>k}c_n
 \ge\frac23c_k.
\]
Hence $\omega\mapsto t_\omega$ is continuous and injective, so
\[
 P_0:=\{t_\omega:\omega\in\Omega\}
\]
is a Cantor set.

\emph{3. The expanding pair.}
Set
\[
 f(x)=2x-u(x)\pmod1.
\]
Its lift $\widetilde f(x)=2x-u(x)$ satisfies
\[
 \widetilde f(x+1)=\widetilde f(x)+2,
 \qquad
 f'\ge2-\|u'\|_\infty\ge\frac{31}{16}>1.
\]
Since $K_\omega$ is nonempty, compact and $T_2$-forward invariant,
an orbit average yields an invariant probability $\mu_\omega$
supported on it. By \eqref{eq:uce-plateau},
$R_{t_\omega}\circ f=T_2$ on $K_\omega$. Thus $\mu_\omega$ is a common
invariant probability and $K_\omega$ is a common forward invariant set, giving
$P_0\subset E\cap E_{\mathrm{set}}(f,T_2)$.

It remains to show that $f$ does not preserve Lebesgue measure.
Since $u$ is $1$-periodic and $u(0)=u(1/2)=0$, strict monotonicity of
$\widetilde f$ gives
\[
 \widetilde f([j/2,(j+1)/2))=[j,j+1)
 \qquad(j=0,1).
\]
Thus, for the standard representative map $q:\T\to[0,1)$,
\[
 q\circ f=q\circ T_2-u
 \qquad\text{Lebesgue almost everywhere}.
\]
Since $u\ge0$ and $u\not\equiv0$,
\[
 \int_\T q\,d(f_*\Leb^1)
 =\frac12-\int_\T u\,d\Leb^1
 <\frac12
 =\int_\T q\,d\Leb^1.
\]
Hence $f_*\Leb^1\ne\Leb^1$. Since rotations preserve
$\Leb^1=\mu_{T_2}$, the acip $\mu_{T_2}$ is not common for any pair
$(R_t\circ f,T_2)$, so $E=E_{\mathrm{exp}}(f,T_2)$.

By \cref{thm:zero},
\(
 \hdim E=0.
\)
The set $E$ is closed by \cref{prop:topological-loci}, hence compact,
and it is uncountable because $P_0\subset E$.

By \cref{lem:atomic-parameters}, the set
$E_{\mathrm{at}}(f,T_2)$ is countable. Thus every common invariant
probability is atomless for
\[
 t\in E\setminus E_{\mathrm{at}}(f,T_2).
\]
Write $P_0\cap E_{\mathrm{at}}(f,T_2)$ as an increasing union of
finite sets $A_n$. Start with $P_0$. At stage $n$, replace each
remaining set by two disjoint nonempty relatively clopen subsets
of diameter at most $2^{-n}$ avoiding $A_n$. This is possible
because every nonempty clopen subset of a Cantor set is perfect.
The intersection of the resulting nested unions is a Cantor set
$P\subset P_0\setminus E_{\mathrm{at}}(f,T_2)$. Since
$P_0\subset E_{\mathrm{set}}(f,T_2)$, the action is not minimal for any
$t\in P$.

Finally, for $0<\varepsilon\le1$, set
\[
 f_\varepsilon(x)=2x-\varepsilon u(x)\pmod1.
\]
The preceding argument applies with $t_\omega$ replaced by
$\varepsilon t_\omega$, so the corresponding exceptional set contains
$\varepsilon P_0$. Moreover, one has $f_\varepsilon\to T_2$ in $C^\infty$.
\end{proof}
\begin{remark}
With $g=T_3$, there are degree-three maps $f\in\E^\infty(\Leb^1)$
arbitrarily $C^\infty$-close to $T_3$ with uncountable
$E_{\mathrm{exp}}(f,T_3)$. To see this, retain the sets $X_\omega$
from \eqref{eq:uce-balance}, and put
$\pi_3(s)=\sum_{j\ge0}s_j3^{-j-1}$ and $K_\omega=\pi_3(X_\omega)$.
Their compact union lies in $(0,1/2)\setminus\{1/3\}$.
Repeat the separating-function construction with all $\chi_n$ supported
in one fixed compact subset of $(0,2/3)\setminus\{1/3\}$, obtaining
$u|_{K_\omega}=t_\omega$ with a Cantor set of values $t_\omega$.
For small $\varepsilon>0$, retain the first two inverse branches
$Q_0,Q_1$ of $x\mapsto3x-\varepsilon u(x)\pmod1$, and set
\[
 Q_2(y)=y+1-Q_0(y)-Q_1(y),\qquad 0\le y\le1.
\]
All three derivatives lie in $(0,1)$, and $Q_j(y)=(y+j)/3$ near
the endpoints for $j=0,1,2$. The branches therefore define a smooth expanding map
$f_\varepsilon$ preserving $\Leb^1$, since $\sum_{j=0}^2Q_j'=1$,
with $f_\varepsilon\to T_3$ in $C^\infty$.
As $R_{\varepsilon t_\omega}\circ f_\varepsilon=T_3$ on $K_\omega$,
any $T_3$-invariant probability supported there witnesses
$\varepsilon t_\omega\in E_{\mathrm{exp}}(f_\varepsilon,T_3)$.
\end{remark}

\end{document}